\documentclass{amsart}

\usepackage{amsmath, amssymb, amsthm}
\usepackage{longtable, pdflscape}
\usepackage{hyperref}
\usepackage[a4paper, bottom=2cm]{geometry}
\usepackage{tikz}
\usepackage{float}
\usepackage{multirow}

\usepackage{enumitem}
\usepackage{xcolor}

\DeclareMathOperator{\SmallGroup}{SmallGroup}
\DeclareMathOperator{\Hom}{Hom}
\DeclareMathOperator{\Aut}{Aut}
\DeclareMathOperator{\Inn}{Inn}
\DeclareMathOperator{\Out}{Out}
\DeclareMathOperator{\Syl}{Syl}
\DeclareMathOperator{\Sym}{Sym}

\DeclareMathOperator{\Alt}{Alt}

\DeclareMathOperator{\Sol}{Sol}

\DeclareMathOperator{\trf}{trf}

\DeclareMathOperator{\G}{G}
\DeclareMathOperator{\UT}{UT}
\DeclareMathOperator{\GL}{GL}
\DeclareMathOperator{\SL}{SL}

\DeclareMathOperator{\SO}{SO}

\DeclareMathOperator{\Dih}{Dih}
\DeclareMathOperator{\SDih}{SDih}

\DeclareMathOperator{\Co}{Co}

\DeclareMathOperator{\He}{He}

\DeclareMathOperator{\Jn}{J}

\DeclareMathOperator{\Mt}{M}
\DeclareMathOperator{\Ly}{Ly}

\newcommand{\bfW}{\mathbf{W}}
\newcommand{\bfV}{\mathbf{V}}

\newcommand{\F}{\mathbb{F}}

\newcommand{\calE}{\mathcal{E}}
\newcommand{\calF}{\mathcal{F}}
\newcommand{\calG}{\mathcal{G}}

\DeclareMathOperator{\PSL}{PSL}
\DeclareMathOperator{\PSp}{PSp}
\DeclareMathOperator{\PSU}{PSU}

\newcommand{\hyp}{\mathfrak{hyp}}
\newcommand{\foc}{\mathfrak{foc}}
\newcommand{\red}{\mathfrak{red}}

\newcommand{\normalIn}{\trianglelefteq}

\theoremstyle{definition}

\newtheorem{definition}{Definition}[section]

\theoremstyle{plain}
\newtheorem{theorem}[definition]{Theorem}

\newtheorem{lemma}[definition]{Lemma}
\newtheorem{proposition}[definition]{Proposition}

\title{Fusion systems on groups of order $2^{10}$}

\author{David Burrell}
\address{Department of Mathematics, University of Florida, 358 Little Hall, Gainesville, FL 32611}
\email{davidburrell@me.com}

\author{Pete Gautam}
\address{Department of Mathematics, University of Manchester, Manchester, M13 9PL, United Kingdom}
\email{pratyush.gautam@manchester.ac.uk}

\author{Justin Lynd}
\address{Department of Mathematics, University of Louisiana at Lafayette, Maxim Doucet Hall, Lafayette, LA 70504}
\email{lynd@louisiana.edu}

\author{Martin van Beek}
\address{Department of Mathematics, University of Manchester, Manchester, M13 9PL, United Kingdom}
\email{martin.vanbeek@manchester.ac.uk}

\keywords{Exotic fusion systems; simple groups}
\subjclass[2020]{20D20, 20D05, 20D15}

\begin{document}

\begin{abstract}
    We classify all reduced, indecomposable fusion systems on groups of order $2^{10}$. As a consequence, we show that the only exotic fusion system on a $2$-group of order at most $2^{10}$ is the Benson--Solomon fusion system $\calF_{\Sol}(3)$.
\end{abstract}

\maketitle

\section{Introduction}

A saturated fusion system on a finite $p$-group $S$ is a category whose objects are the subgroups of $S$ and whose morphisms are injective homomorphisms satisfying axioms modeled on conjugation in finite groups. If $S$ is a Sylow $p$-subgroup of a finite group $G$, the morphisms in the associated $p$-fusion system of $G$, denoted $\calF_S(G)$, are precisely the homomorphisms between subgroups of $S$ induced by conjugation in $G$. A saturated fusion system is \emph{realizable} if it is isomorphic to $\calF_S(G)$ for some finite group $G$ and $S$ a Sylow $p$-subgroup of $G$. Otherwise, it is \emph{exotic}.

Fusion systems on $2$-groups are the objects of study in Aschbacher’s program to simplify a large part of the proof of the classification of the finite simple groups \cite{paper:asc-component}. One aim is to classify a large class of simple $2$-fusion systems of \emph{component type} and use that classification to identify the corresponding finite simple groups. Along the way, one has to contend with both realizable $2$-fusion systems and exotic ones as potential subsystems. 

During the original classification of the finite simple groups, Solomon studied involution centralizers in groups with a Sylow $2$-subgroup isomorphic to that of Conway’s sporadic group $\mathrm{Co}_3$ \cite{sol}. Since $\mathrm{Spin}_7(3)$ has the same Sylow $2$-subgroup as $\mathrm{Co}_3$, this led him to consider the possibility of a finite simple group with a single conjugacy class of involutions and an involution centralizer having the $2$-fusion pattern of $\mathrm{Spin}_7(q)$, $q$ an odd prime power. In modern terms, the fusion pattern he encountered was that of an exotic fusion system. Benson \cite{benson} later gave this fusion pattern a topological interpretation. For each odd prime power $q$, he constructed a $2$-complete space that would have been the $2$-completed classifying space of Solomon's finite simple group, had it existed. A major and longstanding conjecture \cite[Conjecture 60.13]{solomonstancu} in the study of fusion systems asserts that every simple exotic fusion system at the prime $2$ is a \emph{Benson–Solomon} system $\calF_{\mathrm{Sol}}(q)$.

Levi and Oliver \cite{lo-spin7q,lo-spin7q-correction} constructed the $2$-local finite groups associated to the Benson--Solomon systems and identified their classifying spaces with Benson’s spaces up to homotopy. Aschbacher and Chermak \cite{AC} subsequently gave a group theoretic construction of the Benson--Solomon systems. As part of Aschbacher's program, Henke and the third author \cite{HL} obtained a local characterization of all members of the Benson--Solomon family, except the smallest member $\calF_{\mathrm{Sol}}(3)$. They showed that, in the context of Aschbacher's program, if an involution centralizer in an almost simple fusion system $\calF$ has a component isomorphic to $\calF_{\mathrm{Sol}}(q)$ then the unique minimal normal subsystem is isomorphic to $\calF_{\mathrm{Sol}}(q^2)$. In this paper we characterize the smallest member of the family by a different property: $\calF_{\mathrm{Sol}}(3)$ is the unique exotic fusion system, up to isomorphism, on a $2$-group of order $2^{10}$.

Rather than an extension of \cite{HL}, this paper is best considered as a continuation of \cite{aov}. In \cite{aov}, Andersen, Oliver, and Ventura identified a number of necessary conditions for a $2$-group to support a reduced fusion system, carried out a computer search for those $2$-groups using the existing databases of $2$-groups of order at most $2^9$ (surprisingly few passed all the tests), and then classified all reduced, indecomposable fusion systems on the remaining $2$-groups. They found no exotic $2$-fusion systems up to that point. In this paper, we extend their work via a similar computational approach, classifying all reduced, indecomposable fusion systems on groups of order $2^{10}$ by first sifting through $2$-groups in a database of $2$-groups of order $2^{10}$ recently compiled by the first author \cite{paper:1024}. Combining \cite{aov} with the work here, we prove the following result.

\begin{theorem}
Let $\calF$ be a saturated fusion system on $S$, a non-trivial $2$-group of order at most $2^{10}$. If $\calF$ is reduced and indecomposable then $\calF$ is isomorphic to the $2$-fusion system of a finite simple group or $\calF \cong \calF_{\Sol}(3)$. Moreover, if $\calF$ is an exotic fusion system on $S$, a non-trivial $2$-group of order at most $2^{10}$, then $|S|=2^{10}$ and $\calF \cong \calF_{\Sol}(3)$.
\end{theorem}

Recall that a saturated $2$-fusion system $\calF$ is reduced if $O_2(\calF)=1$ and $\calF$ has no proper normal subsystems of $2$-power index or of odd index. It is indecomposable if it admits no non-trivial direct product decomposition. These conditions enter the realization problem because an exotic system has an exotic reduction on a section of its underlying $2$-group \cite{aov1, bmor}. Among the groups of order $2^{10}$, exactly nine support a reduced, indecomposable fusion system. Theorem~\ref{thm:main} lists the thirteen systems on these groups up to isomorphism. All thirteen are simple, and twelve are realized by finite simple groups.

There are approximately $49$ billion groups of order $2^{10}$ (see \cite{paper:1024}). The first author computed $683 \ 875 \ 133$ groups of order $2^{10}$, including all groups of $2$-class at least $3$. This is available as part of the GAP package \cite{GRPS1024}. If $S$ is a group of order $2^{10}$ with $2$-class at most $2$, then $S$ has nilpotency class at most $2$. By a classical result of Burnside, there are no reduced fusion systems on abelian groups (see, for example, \cite[Theorem 1.1]{cra}). Moreover, the fourth author has classified all reduced fusion systems on groups of nilpotency class $2$ in \cite{vb-class2}. As such, it suffices to investigate the groups constructed by Burrell to classify reduced, indecomposable fusion systems on groups of order $2^{10}$.

We make use of GAP \cite{GAP4} to determine all reduced, indecomposable fusion systems on groups of order $2^{10}$. In particular, we extend the algorithm given in \cite[Section 2]{aov} that provides a list of tests that a group must satisfy to support reduced fusion systems. The code is part of the \texttt{FusionSystems} package version $0.1$ \cite{PACKAGE}. When we run the code on the groups constructed by Burrell, only $69$ groups pass all the tests. These $69$ groups include those that are known to support reduced fusion systems, along with some further groups that are Sylow $2$-subgroups of direct products of simple groups. Due to the interest in fusion systems on groups of order $2^{10}$, there are only two groups of order $2^{10}$ that support reduced fusion systems for which the classification of their possible $2$-fusion is not already present in the literature -- Sylow $2$-subgroups of $\PSL_4(9)$ and $\Alt(14)$. We classify all reduced fusion systems on these groups in this paper.

\begin{theorem}
    Let $S$ be a Sylow $2$-subgroup of $\PSL_4(9)$. If $\calF$ is a reduced fusion system on $S$, then $\calF$ is isomorphic to the fusion system of $\PSL_4(9)$.
\end{theorem}

\begin{theorem}
    Let $S \cong (\Dih(8) \wr C_2) \times \Dih(8)$. If $\calF$ is a reduced fusion system on $S$, then $\calF$ is isomorphic to the fusion system of $\Alt(14)$, $\Omega^-_8(3)$, $\Alt(10) \times \Alt(6)$, or $\PSL_4(3) \times \Alt(6)$.
\end{theorem}

The Sylow $2$-subgroup $S$ of $\Alt(14)$ is particularly stubborn, illustrating the difficulty in passing from a direct product decomposition of a $2$-group to a corresponding splitting of a saturated fusion system supported on it. As Oliver observes in \cite[Section~7]{oli-split}, $\Alt(14)$ is a typical example where the hypotheses of his splitting theorems fail. Our classification shows that, up to isomorphism, $S$ is the only decomposable group of order $2^{10}$ that supports a reduced, indecomposable fusion system. It supports exactly two, induced by $\Alt(14)$ and $\Omega^-_8(3)$.

We highlight some optimizations that made the code incredibly efficient. 
In \cite[Theorem 3.6]{paper:paper-2}, the second author provides a way to compute a set of candidates for essential subgroups without finding all subgroups of $S$ (cf. the definition of $\mathfrak{P}(S)$ just after Proposition~\ref{prp:2.3}). 
This allows us to find these subgroups much faster. 
Moreover, \cite[Corollary 3.12]{paper:paper-2} provides another effective test -- if no candidate has the form $C_S(x)$ for some involution $x \in S$, then $S$ does not support a reduced fusion system. When we run the code on $683.9$ million groups of order $2^{10}$, only $556 \ 933$ groups pass this test. We further remark that the number of proper subgroups of the form $C_S(x)$ up to $S$-conjugacy is $5$ on average. This allowed the code to run in $5.7$ days using the HPC cluster at the University of Manchester. On average, it took around $3$ hours to test $100 \ 000$ groups of order $2^{10}$ using this code. Without these optimizations to the tests in \cite[Section 2]{aov}, it took around $80$ hours to test $100 \ 000$ groups (for a discussion, see the final remarks in Section \ref{sec:main}). 

We briefly describe the structure of the paper. Section \ref{sec:background} recalls some background results in group theory and fusion systems. Section \ref{sec:algorithm} describes the tests used in the GAP package. Section \ref{sec:main} classifies all reduced, indecomposable fusion systems on groups of order $2^{10}$ assuming the conclusions of Section \ref{sec:l49} and Section \ref{sec:a14}. Section \ref{sec:l49} determines all reduced fusion systems on a Sylow $2$-subgroup of $\PSL_4(9)$, while Section \ref{sec:a14} classifies all reduced fusion systems on a Sylow $2$-subgroup of $\Alt(14)$.

Our notation and terminology are standard for the most part, following standard textbooks such as \cite{ks06} for group theory, and \cite{ako} and \cite{cra} for fusion systems. Throughout, for a $p$-group $P$, its \emph{rank} is the dimension of $P/\Phi(P)$; $J(P)$ denotes the \emph{Thompson subgroup} of $P$: the subgroup of $P$ generated by all elementary abelian subgroups of $P$ of maximal possible rank. A \emph{natural} $\Sym(3)$-module is the unique irreducible $2$-dimensional $\F_2$-module for $\Sym(3)\cong \GL_2(2)$. An $\F_2$-permutation module for $\Sym(3)$ will always be the $\F_2$-module obtained from the natural action of $\Sym(3)$ on three points.

\section{Background} \label{sec:background}
In this section, we go through some background in group theory and fusion systems that we shall make use of in this paper.

\subsection{Group Theory} We make use of standard results in group theory, as can be found in \cite{ks06}. We list the key results that we continually use in this work.

We shall make use of the following results liberally throughout the paper without explicit reference.
\begin{lemma}[Coprime Action]
    Let $G$ be a finite group that acts coprimely on a finite group $A$, and let $B\normalIn A$ be a $G$-invariant subgroup of $A$. Then the following hold:
    \begin{enumerate}
        \item $C_{A/B}(G) = C_A(G)B/B$;
        \item if $G$ acts trivially on $A/B$ and $B$, then $G$ acts trivially on $A$;
        \item if $G$ acts trivially on $A/\Phi(A)$, then $G$ acts trivially on $A$;
        \item $A = [A,G] C_A(G)$ and if $A$ is abelian, $A = [A,G] \times C_A(G)$.
    \end{enumerate}
\end{lemma}
\begin{proof}
    (1) and (2) are given in \cite[8.2.2]{ks06}. (3) is proven in \cite[8.2.9]{ks06}. (4) is proven in \cite[8.2.7]{ks06}.
\end{proof}

We can strengthen (3) from the previous lemma by the following result of Burnside.

\begin{lemma}[Burnside] \label{lm:burnside}
    Let $S$ be a finite $p$-group. Then $C_{\Aut(S)}(S/\Phi(S))$ is a normal $p$-subgroup of $\Aut(S)$.
\end{lemma}
\begin{proof}
    See \cite[8.2.9(b)]{ks06}.
\end{proof}

\subsection{Fusion Systems} We refer the reader to \cite{ako} and \cite{cra} for background on fusion systems. Throughout, let $S$ be a finite $p$-group.

Let $\calF$ be a fusion system on $S$, and let $\calE(\calF)$ denote the essential subgroups of $\calF$. The following result illustrates the importance of $\calE(\calF)$.
\begin{theorem}[Alperin-Goldschmidt]
    Let $\calF$ be a saturated fusion system on $S$. Then 
    \[\calF = \langle \Aut_\calF(S), \Aut_\calF(E) \mid E \in \calE(\calF) \rangle_S.\]
\end{theorem}
\begin{proof}
    This is given in \cite[Theorem I.3.5]{ako} and \cite[Proposition 7.25]{cra}.
\end{proof}

\begin{lemma} \label{lm:transvection}
Let $G$ be a finite group with $T\in\Syl_2(G)$. Suppose that $G$ has a strongly $2$-embedded subgroup and that $V$ is a faithful $\F_2G$-module. If there is $1\ne t\in T$ such that $[V \colon C_V(t)]=2$, then $O^{2'}(G)\cong \Sym(3)$. 

In particular, if $\calF$ is a saturated fusion system on a finite $2$-group $S$, $E \in \calE(\calF)$, $G_E:=O^{2'}(\Out_{\calF}(E))$ and $V$ is a faithful $\F_2G_E$-module such that $[V\colon C_V(t)]=2$ for some $1\ne t\in \Out_S(E)$, then $G_E\cong \Sym(3)$.
\end{lemma}
\begin{proof}
See \cite[2.4.1(1)]{paper:asc-component}.
\end{proof}

We define the \emph{hyperfocal} and the \emph{focal} subgroup of a saturated fusion system $\calF$ on $S$ as follows:
\begin{align*}
    \hyp(\calF) &:= \langle [A, \phi] \mid A \leq S, \phi \in O^{p}(\Aut_\calF(A)) \rangle \\
    \foc(\calF) &:= \langle [A, \phi] \mid A \leq S, \phi \in \Aut_\calF(A) \rangle = S' \hyp(\calF).
\end{align*}
By \cite[Theorem I.7.4]{ako}, if $\calF$ is saturated then there exists a unique saturated subsystem $O^p(\calF)$ of $\calF$ defined on $\hyp(\calF)$ such that for all $A \leq \hyp(\calF)$, we have $O^p(\Aut_\calF(A)) \leq \Aut_{O^p(\calF)}(A)$.

We recall the definition of the subsystem $O^{p'}_*(\calF)$ of $\calF$ generated by $O^{p'}(\Aut_\calF(P))$ for all $P \leq S$. This is not necessarily a saturated subsystem of $\calF$. We set
\[\Aut_\calF^0(S) := \langle \alpha \in \Aut_\calF(S) \mid \alpha|_P \in \Hom_{O^{p'}_*(\calF)}(P,S) \textrm{ for some } P \in \calF^c \rangle.\]
By \cite[Theorem I.7.7]{ako}, if $\calF$ is saturated then there exists a unique saturated subsystem $O^{p'}(\calF)$ of $\calF$ defined on $S$ containing $O^{p'}_*(\calF)$ such that $\Aut_{O^{p'}(\calF)}(S) = \Aut_\calF^0(S)$.

We denote by $O_p(\calF)$ the largest subgroup $A$ of $S$ that is normal in $\calF$. We say that $\calF$ is \emph{reduced} if $\calF$ is saturated, $O_p(\calF) = 1$, $O^p(\calF) = \calF$ and $O^{p'}(\calF) = \calF$.

We shall make use of the following lemma throughout this paper.
\begin{lemma} \label{lm:weak-closure-to-normality}
    Let $\calF$ be a saturated fusion system on a finite $p$-group $S$, and let $A \leq S$. Then the following are equivalent:  
    \begin{enumerate}
        \item $A$ is normal in $\calF$.
        \item $A$ is $\Aut_\calF(S)$-invariant and for all $E \in \calE(\calF)$, $A \leq E$ and is $\Aut_\calF(E)$-invariant.
        \item $A$ is $\Aut_\calF(S)$-invariant and for all $E \in \calE(\calF)$, $A \leq E$ and is $O^{p'}(\Aut_\calF(E))$-invariant.
        \item $A$ is $\Aut_\calF(S)$-invariant and for all $E \in \calE(\calF)$, $A \leq E$ and is $O^p(O^{p'}(\Aut_\calF(E)))$-invariant.
    \end{enumerate}
\end{lemma}
\begin{proof}
    Note that \cite[Proposition I.4.5]{ako} shows that $(1) \iff (2)$. It is clear that $(2) \implies (3) \implies (4)$. 

    Assume that $A$ is $\Aut_\calF(S)$-invariant and for all $E \in \calE(\calF)$, $A \leq E$ and is $O^{p'}(\Aut_\calF(E))$-invariant. We define
    \[\calE_0 := \langle O^{p'}(\Aut_\calF(E)) \mid E \in \calE(\calF) \rangle_S.\]
    By \cite[Lemma 2.7]{or-fsg} and the following remark, we infer that $\calE_0 = O^{p'}_*(\calF)$. Let $E \in \calE(\calF)$ and $\alpha \in \Aut_\calF(E)$. Appealing to \cite[Lemma I.7.6(a)]{ako}, we can decompose $\alpha = \beta \gamma$, where $\beta \in \Aut_\calF(S)$ and $\gamma$ lies in $\calE_0$. By the definition of $\calE_0$, we see that
    \[\gamma = \gamma_1 \gamma_2 \dots \gamma_n,\]
    where $\gamma_i \in O^{p'}(\Aut_\calF(E_i))$ for $E_i \in \calE(\calF)$. By assumption, $A \beta = A$ and $A \gamma_i = A$ for each $1 \leq i \leq n$. Thus, $A \alpha = A$. This implies that $\Aut_\calF(E)$ normalizes $A$. We deduce that $(3) \implies (2)$.

    Assume next that $A$ is $\Aut_\calF(S)$-invariant and for all $E \in \calE(\calF)$, $A \leq E$ and is $O^p(O^{p'}(\Aut_\calF(E)))$-invariant. As $E \in \calE(\calF)$, it follows that $\Aut_S(E)$ is a Sylow $p$-subgroup of $O^{p'}(\Aut_\calF(E))$. Since $[O^{p'}(\Aut_\calF(E)) : O^p(O^{p'}(\Aut_\calF(E)))]$ is a power of $p$, we deduce that
    \[O^{p'}(\Aut_\calF(E)) = O^p(O^{p'}(\Aut_\calF(E))) \cdot \Aut_S(E).\]
    By assumption, $A$ is $\Aut_\calF(S)$-invariant. This implies that $\Aut_S(E)$ normalizes $A$. We conclude that $A$ is $O^{p'}(\Aut_\calF(E))$-invariant for each $E \in \calE(\calF)$. Therefore, $(4) \implies (3)$.
\end{proof}

\section{The algorithm} \label{sec:algorithm}
In this section, we present the tests we use to determine whether a group supports reduced fusion systems. There is a specific list of tests we use on a given $p$-group $S$, along with the tests to check whether a subgroup $E$ of $S$ can be essential in some saturated fusion system $\calF$ on $S$. This is an extension of \cite[Section 2]{aov}. 

Let $S$ be a $p$-group and $P \leq S$. We denote by $\trf^S_P$ the transfer homomorphism $S \to P/P'$, and by ${\trf'}^S_P$ the transfer homomorphism $S \to P/\Phi(P)$. Let $\calF$ be a fusion system on $S$. We say that a subgroup $E \in \calE(\calF)$ is \emph{maximally essential} if it is not properly contained in any $E_0 \in \calE(\calF)$. We denote by $\calE_0(\calF)$ the set of maximally essential subgroups in $\calF$.

\begin{lemma} \label{lm:transfer-AOV}
    Let $\calF$ be a saturated fusion system on a finite $2$-group $S$ with $O^2(\calF) = \calF$. If $\Aut(S)$ is a $2$-group, then
    \[\bigcap_{E \in \calE(\calF)} \ker(\trf^S_E) = \bigcap_{E \in \calE_0(\calF)} \ker(\trf^S_E) = S'\]
    and
    \[\bigcap_{E \in \calE(\calF)} \ker({\trf'}^S_E) = \bigcap_{E \in \calE_0(\calF)} \ker({\trf'}^S_E) = \Phi(S).\]
\end{lemma}
\begin{proof}
    Let $E_0 \in \calE(\calF)$. Then $E_0$ is contained in some $E \in \calE(\calF)$ that is maximally essential. By the transitivity of the transfer homomorphism, we infer that $\trf_{E_0}^S =  \trf_{E_0}^E \circ \trf_E^S$. This implies that $\ker(\trf_E^S) \leq \ker(\trf_{E_0}^S)$. Thus,
    \[\bigcap_{E \in \calE(\calF)} \ker(\trf_E^S) = \bigcap_{E \in \calE_0(\calF)} \ker(\trf_E^S).\]
    Since $O^2(\calF) = \calF$ and $\Aut(S)$ is a $2$-group, an argument as in \cite[Lemma 2.1]{aov} further reveals that
    \[\bigcap_{E \in \calE(\calF)} \ker(\trf_E^S) = S'.\]
    A similar argument proves the second assertion.
\end{proof}

\begin{proposition} \label{prp:2.3}
    Let $S$ be a finite $2$-group and let $E \leq S$. Assume that $\calF$ is a saturated fusion system on $S$ with $E \in \calE(\calF)$. Then the following conditions hold:
    \begin{enumerate}[label=\textbf{(\alph*)}]
        \item $S \neq E$ and $C_S(E) = Z(E)$.
        \item Let $U_0 := \langle x \in Z_2(S) \mid |[x, S]| \leq 2 \rangle$. Then either:
        \begin{itemize}
            \item $U_0 \leq E$, or
            \item $E = C_S(x)$ for some involution $x \in S$ and $[N_S(E) : E] = 2$.
        \end{itemize}
        \item We have $C_{N_S(E)}(E/\Phi(E)) = E$.
        \item If $k$ is such that $|\Out_S(E)| = 2^k \geq 4$, then for all $s \in \Out_S(E)$, either $s = 1$ or $|[s, E/\Phi(E)]| > 2$.
        \item If $r$ is the rank of $E$, then there is a subgroup $G$ of $\GL_r(2)$ containing a strongly $2$-embedded subgroup such that $\Out_S(E)$ is isomorphic to a Sylow $2$-subgroup of $G$.
        \item If $\Out_S(E)$ is elementary abelian of order $2^a$, then $2^{a}-1$ divides:
        \begin{itemize}
            \item $|N_{\Aut(E)}(\Aut_S(E))|$, 
            \item $[N_{\Out(E)}(\Out_S(E)) : C_{\Out(E)}(\Out_S(E))]$, and 
            \item $|\Aut(N_S(E))|$.
        \end{itemize}
        \item $\Aut(E)$ is not a $2$-group.
        \item $|O_2(\Aut(E)) \cap \Aut_S(E)| = [E : Z(E)]$.
    \end{enumerate}
\end{proposition}
\begin{proof}
    Note that $\textbf{(a)}$ follows by definition. Parts \textbf{(b)}, \textbf{(c)}, \textbf{(d)} and \textbf{(f)} are given in \cite[Proposition 2.3]{aov}. Part \textbf{(h)} is proven in \cite[Proposition 4.8(2)]{algorithms}. Part \textbf{(g)} can be found in \cite[Proposition 3.3(b)]{ov}. We prove \textbf{(e)}. Consider the natural map $\pi \colon \Aut_\calF(E) \to \Aut(E/\Phi(E))$. Then 
    \[\Inn(E) \leq \ker(\pi) \leq O_2(\Aut_\calF(E)) = \Inn(E).\]
    This implies that $\Out_\calF(E)$ is isomorphic to a subgroup of $\Aut(E/\Phi(E))$. As $E$ has rank $r$, it follows that $\Aut(E/\Phi(E)) \cong \GL_r(2)$. By assumption, $\Out_S(E)$ is a Sylow $2$-subgroup of $\Out_\calF(E)$, which has a strongly $2$-embedded subgroup. The result now follows by setting $G := \Out_\calF(E)$.
\end{proof}

Let $\mathfrak{P}(S)$ be the set of subgroups $E$ of $S$ that satisfy the conditions \textbf{(a)}--\textbf{(h)} of Proposition~\ref{prp:2.3}. Each subgroup of $S$ essential in some saturated fusion system on $S$ is in $\mathfrak{P}(S)$. Thus, the results of \cite[Section~3]{paper:paper-2}, which are stated for the set of such subgroups, hold for $\mathfrak{P}(S)$. 
We fix a central series
\[
1 = Z_0 \leq Z_1 \leq \dots \leq Z_n = S,
\]
where $[Z_{i+1} : Z_i] = p$, and where $Z_j = S'$ for some $1 \leq j \leq n$. 
For $0 \leq i < j$, we define the projection map $\pi_i \colon S \to S/Z_i$, and the sets
\[
\mathfrak{C}_i := \{E \in \mathfrak{P}(S) \mid E = \pi_i^{-1}(C_{S/Z_i}(x)) \text{ for some $x \in S/Z_i$ of order $p$}\}
\]
and $\mathfrak{C} = \bigcup_{i=0}^{j-1} \mathfrak{C}_i$. 
Each $\mathfrak{C}_i$ is closed under $S$-conjugacy. 
The set of subgroups $C_S(x) \in \mathfrak{P}(S)$ with $x \in S$ an involution is closed under $\Aut(S)$-conjugacy and is contained in $\mathfrak{C}$. 
We note that for any saturated fusion system $\calF$ on $S$ and $E \in \calE(\calF)$, $E$ is $\calF$-conjugate to some subgroup in $\mathfrak{C}$ by \cite[Theorem 3.6]{paper:paper-2}.

We say that $Q$ is \emph{semi-characteristic} in a finite $p$-group $P$ if $Q$ is normal in $P$ and is $O^p(O^{p'}(\Aut(P)))$-invariant. Note that this is distinct, yet closely related, to the definition of semi-characteristic subgroups in \cite{aov}.

\begin{proposition} \label{prp:2.2}
    Assume $\calF$ is a reduced fusion system over a non-trivial $2$-group $S$. Assume that $S$ is not isomorphic to $\Dih(2^n)$, $\SDih(2^n)$ or $C_{2^a} \wr C_2$. Then the following hold:
    \begin{enumerate}[label=\textbf{(\alph*)}]
        \item There is an involution $x \in S$ such that $C_S(x) \in \mathfrak{P}(S)$. 
        \item If $S$ has class $c$, then $\exp(Z(S)) \leq 2^{c-1}$.
        \item $S'$ is not cyclic.
        \item $C_S(Z_2(S))$ is not an abelian subgroup of index $2$ in $S$. Moreover, there is no $x \in S$ such that $V := C_S(x)$ is an elementary abelian subgroup with $[N_S(V) : V] = 2$.
        \item $[\Omega_1(Z(S)) : \Omega_1(Z(S)) \cap S'] \neq 2$. Moreover, if $\Aut(S)$ is a $2$-group, then $\Omega_1(Z(S)) \leq S'$.
        \item $|\mathfrak{C}| \geq 2$, and if $\Aut(S)$ is a $2$-group, then not all subgroups in $\mathfrak{C}$ are conjugate in $S$.
        \item If $\Aut(S)$ is a $2$-group, then
        \[\bigcap_{E \in \mathfrak{C}} \ker(\trf^S_E) = S' \textrm{ and } \bigcap_{E \in \mathfrak{C}} \ker(\trf'^S_E) = \Phi(S).\]
        \item If $A$ is a normal subgroup of $S$ that is semi-characteristic in each $E \in \mathfrak{P}(S)$, then $A = 1$. 
        \item For each $E \in \mathfrak{P}(S)$, let $Q_E$ be the semi-characteristic closure of $[N_S(E), E]$ in $E$. Then $\langle [O^2(\Aut(S)), S], Q_E \mid E \in \mathfrak{P}(S) \rangle = S$. 
    \end{enumerate}
\end{proposition}
\begin{proof}
    Part \textbf{(a)} follows from \cite[Corollary 3.12]{paper:paper-2}. Part \textbf{(b)} is shown in \cite{paper:LP}. Parts \textbf{(c)} and \textbf{(d)} are given in \cite[Proposition 5.2]{aov2}. Part \textbf{(e)} follows from \cite[Corollary I.8.5]{ako}.
    
    \begin{enumerate}[label=\textbf{(\alph*)}, start=6] 
        \item By \textbf{(a)}, we may fix an involution $x$ with $A := C_S(x) \in \mathfrak{P}(S)$. Then $A \in \mathfrak{C}$. Assume on the contrary that $\mathfrak{C} = \{A\}$. As every subgroup in $\calE(\calF)$ is $\calF$-conjugate to $A$, we infer that there is no essential subgroup $E \in \calE(\calF)$ properly containing $A$. Appealing to the Alperin-Goldschmidt Theorem, it follows that $A^\calF = A^{\Aut_\calF(S)}$. For $\alpha \in \Aut_\calF(S)$, $A\alpha = C_S(x\alpha)$ lies in $\mathfrak{P}(S)$, hence in $\mathfrak{C}$. So $A\alpha = A$, and hence $\calE(\calF) \subseteq \{A\}$. But then Lemma \ref{lm:weak-closure-to-normality} reveals that $A \normalIn \calF$, a contradiction.

        Assume now that every subgroup in $\mathfrak{C}$ is $S$-conjugate and $\Aut(S)$ is a $2$-group. Using a similar argument to the one above, we deduce that if $A \in \mathfrak{C}$, then $A^\calF = A^{\Aut_\calF(S)}$. As $\Aut(S)$ is a $2$-group, it follows that $\Aut_\calF(S) = \Inn(S)$, so that $A^\calF = A^S$. Since $A$ is a proper subgroup of a $p$-group $S$, $\langle A^S \rangle$ is contained in a maximal subgroup $M$ of $S$. But then
        \[\foc(\calF) = \langle [\Aut_{\calF}(S), S], [O^{p'}(\Aut_\calF(A)), A]^S \rangle \leq \langle S', A^S \rangle \leq M < S.\]
        This implies that $O^2(\calF)$ is defined on $\hyp(\calF) \leq \foc(\calF) < S$. Thus, $O^2(\calF) \neq \calF$, and so $\calF$ cannot be reduced.

        \item Let $E \in \calE(\calF)$ be maximally essential. By \cite[Theorem 3.6]{paper:paper-2}, we know that $E$ is $\calF$-conjugate to some $E_0 \in \mathfrak{C}$. Since $E$ is maximally essential in $\calF$, we deduce that $E$ and $E_0$ are $\Aut_\calF(S)$-conjugate by the Alperin-Goldschmidt Theorem. As $\Aut(S)$ is a $2$-group, we infer that $\Aut_\calF(S) = \Inn(S)$. Moreover, since $\mathfrak{C}$ is closed under $S$-conjugacy, it follows that $E \in \mathfrak{C}$. Then Lemma \ref{lm:transfer-AOV} reveals that
        \[S' = \bigcap_{E \in \calE_0(\calF)} \ker(\trf_E^S) \geq \bigcap_{E \in \mathfrak{C}} \ker(\trf_E^S).\]
        We recall that $\ker(\trf_E^S) \geq S'$ for any $E \leq S$. Thus,
        \[S' = \bigcap_{E \in \mathfrak{C}} \ker(\trf_E^S).\]
        A similar argument proves the second assertion.
        
        \item Assume that there exists a non-trivial subgroup $A \normalIn S$ that is $O^2(O^{2'}(\Aut(E)))$-invariant for each $E \in \calE(\calF)$. We shall choose $A$ to be the largest subgroup of $S$ (with respect to inclusion) satisfying this property. Let $\alpha \in \Aut_\calF(S)$. We recall that $E \in \calE(\calF)$ if and only if $E\alpha^{-1} \in \calE(\calF)$. Thus, $\langle A, A\alpha \rangle$ is $O^2(O^{2'}(\Aut(E)))$-invariant for each $E \in \calE(\calF)$. By the maximality of $A$, it follows that $\langle A, A\alpha \rangle = A$, so that $A\alpha = A$. In other words, $A$ is normalized by $\Aut_\calF(S)$. As $A$ is also normalized by $O^2(O^{2'}(\Aut_\calF(E)))$ for each $E \in \calE(\calF)$, it follows by Lemma \ref{lm:weak-closure-to-normality} that $A$ is normal in $\calF$. This contradicts that $\calF$ is reduced.
        
        \item We set
        \[H := \langle [O^2(\Aut(S)), S], Q_E \mid E \in \mathfrak{P}(S)\rangle.\]
        For $E \in \calE(\calF)$, as
        \[[N_S(E), Q_E] \leq [N_S(E), E] \leq Q_E,\]
        we deduce that $Q_E$ is invariant under $\Aut_S(E)$. By assumption, we also know that $Q_E$ is $O^2(O^{2'}(\Aut_\calF(E)))$-invariant. Thus, $Q_E$ is $O^{2'}(\Aut_\calF(E))$-invariant. As $[N_S(E), E] \leq Q_E$, we take closure in $O^{2'}(\Aut_\calF(E))$ to deduce that $[O^{2'}(\Aut_\calF(E)), E] \leq Q_E$. This implies that
        \begin{align*}
            S &= \foc(\calF) \\
            &= \langle [\Aut_{\calF}(S), S], [O^{2'}(\Aut_\calF(E)), E] \mid E \in \calE(\calF) \rangle \\
            &= \langle S', [O^2(\Aut_{\calF}(S)), S], [O^{2'}(\Aut_\calF(E)), E] \mid E \in \calE(\calF) \rangle \\
            &\leq \langle S', [O^2(\Aut(S)), S], Q_E \mid E \in \calE(\calF) \rangle \\
            &\leq S' H \leq S.
        \end{align*}
        Thus, $S'H = S$, and we conclude that $H = S$.
    \end{enumerate}
\end{proof}
\noindent We remark that although Propositions \ref{prp:2.3} and \ref{prp:2.2} are stated at $p=2$, many of these results also hold for odd primes.

The tests given in Propositions \ref{prp:2.3} and \ref{prp:2.2} form part of the GAP package \texttt{FusionSystems}, version $0.1$ \cite{PACKAGE}. Note that the ordering of the tests is preserved to ensure that the code runs efficiently. When computing $\mathfrak{P}(S)$, we further optimize the code by keeping track of groups of order up to $2^8$ whose outer automorphism group has a subgroup $G$ containing a strongly $2$-embedded subgroup, along with the structure of a Sylow $2$-subgroup of $G$. This is possible as a consequence of the GAP function \texttt{IdGroup}, which determines up to isomorphism all $2$-groups of order up to $2^8$.

Although the GAP package currently does not support storing fusion systems, we are able to construct \emph{automizer sequences} -- these specify choices of automorphism subgroups of the members of $\mathfrak{P}(S)$ (see \cite[Definition 3.8]{algorithms} for a more precise definition). We have implemented a function that checks whether a subgroup $A$ of $S$ satisfies the surjectivity property (see \cite[Section 6.1]{cra}) with respect to a given automizer sequence. By \cite[Theorem 6.16]{cra}, checking this property on $\calF$-centric subgroups is equivalent to testing that the fusion system $\calF$ corresponding to the given automizer sequence is saturated. We make use of this test throughout to control the number of saturated fusion systems $\calF$ there can exist on $S$ with all possible automizer sequences for a fixed choice of $\calE(\calF)$, up to isomorphism. This code is part of the GAP package \cite{PACKAGE}; the GAP files performing the saturation tests in the relevant cases are given in the Zenodo repository \cite{zenodo}.

\section{Reduced fusion systems on groups of order \texorpdfstring{$2^{10}$}{1024}} \label{sec:main}
We now classify all reduced, indecomposable fusion systems on groups of order $1024$. The group $\UT_n(q)$ consists of upper-triangular $n \times n$ matrices over $\F_q$ with $1$'s on the diagonal. This is a Sylow $p$-subgroup of $\SL_n(q)$. If $G$ is a group, we say that a Sylow $2$-subgroup of $G$ is of \emph{type} $G$.
\begin{table}
    \centering
    \begin{tabular}{c|c}
        Test & Number of groups \\
        \hline
        Dihedral or semidihedral & $2$ \\
        Class $\leq 2$ & $16 \ 060 \ 037$ \\
        Test \textbf{(a)} & $667 \ 258 \ 161$ \\
        Test \textbf{(b)} & $3 \ 307$ \\
        Test \textbf{(c)} & $329$ \\
        Test \textbf{(d)} & $612$ \\
        Test \textbf{(e)} & $68 \ 251$ \\
        Test \textbf{(f)} & $446 \ 185$ \\
        Test \textbf{(g)} & $34 \ 476$ \\
        Test \textbf{(h)} & $3 \ 561$ \\
        Test \textbf{(i)} & $143$ \\
        Passes all tests & $69$
    \end{tabular}
    \caption{The number of groups of order $2^{10}$ in the GAP package \cite{GRPS1024} where the given test in Proposition \ref{prp:2.2} is the first one the group fails.\label{tbl:prog}}
\end{table}

\begin{theorem} \label{thm:main}
    Let $\calF$ be a reduced, indecomposable fusion system over a group $S$ of order $1024$. Then one of the following holds:
    \begin{enumerate}[label=(\alph*)]
        \item $S \cong \Dih(1024)$, and $\calF$ is isomorphic to the fusion system of $\PSL_2(q)$ where $q \equiv \pm 1023 \bmod{2048}$.
        \item $S \cong \SDih(1024)$, and $\calF$ is isomorphic to the fusion system of $\PSL_3(q)$ where $q \equiv 255 \bmod{512}$.
        \item $S \cong (Q_{32} \times_{C_2} Q_{32}) \overset{t}{\rtimes} C_2$, and $\calF$ is isomorphic to the fusion system of $\PSp_4(17)$.
        \item $S \cong (C_{16} \times C_{16}) \overset{-1,t}{\rtimes} C_2^2$, and $\calF$ is isomorphic to the fusion system of $\G_2(17)$.
        \item $S \cong (C_8 \times C_8 \times C_2) \rtimes \Dih(8)$, and $\calF$ is isomorphic to the fusion system of $\PSL_4(9)$.
        \item $S \cong (\Dih(8) \wr C_2) \times \Dih(8)$, and $\calF$ is isomorphic to the fusion system of $\Alt(14)$, or $\Omega^-_8(3)$.
        \item $S$ is of type $\PSL_5(2)$, and $\calF$ is isomorphic to the fusion system of $\PSL_5(2)$, $\Mt_{24}$, or $\He$.
        \item $S$ is of type $\PSU_5(2)$, and $\calF$ is isomorphic to the fusion system of $\PSU_5(2)$.
        \item $S$ is of type $\Co_3$, and $\calF$ is isomorphic to $\calF_{\Sol}(3)$ or the fusion system of $\Co_3$.
    \end{enumerate}
    The fusion system in each case listed above is simple.
\end{theorem}

\begin{table}
    \centering 
    \begin{tabular}{c|c|c}
        ID & Description & Reference \\
        \hline
        \#3503858 & $(C_4 \wr C_2) \times (C_4 \wr C_2)$ & \cite[Theorem C]{oli-split} \\
        \#7196085 & $\Dih(32) \times \Dih(32)$ & \cite[Theorem C]{oli-split} \\
        \#7196095 & $\Dih(32) \times \SDih(32)$ & \cite[Theorem C]{oli-split} \\
        \#7196136 & $\SDih(32) \times \SDih(32)$ & \cite[Theorem C]{oli-split} \\
        \#7797408 & $\Dih(8) \times (C_8 \wr C_2)$ & \cite[Theorem C]{oli-split} \\
        \#7809356 & $\Dih(32) \times (C_4 \wr C_2)$ & \cite[Theorem C]{oli-split}\\
        \#7809370 & $\SDih(32) \times (C_4 \wr C_2)$ & \cite[Theorem C]{oli-split}\\
        \#8817089 & $\Dih(16) \times \Dih(64)$ & \cite[Theorem C]{oli-split} \\
        \#8817093 & $\Dih(16) \times \SDih(64)$ & \cite[Theorem C]{oli-split} \\
        \#8817160 & $\SDih(16) \times \Dih(64)$ & \cite[Theorem C]{oli-split} \\
        \#8817169 & $\SDih(16) \times \SDih(64)$ & \cite[Theorem C]{oli-split} \\
        \#8844682 & $\Dih(8) \times \Dih(128)$ & \cite[Theorem C]{oli-split} \\
        \#8844686 & $\Dih(8) \times \SDih(128)$ & \cite[Theorem C]{oli-split} \\
        \#401055406 & $\UT_4(2) \times \Dih(16)$ & \cite[Theorem B]{oli-split} \\
        \#401057784 & $\UT_4(2) \times \SDih(16)$ & \cite[Theorem B]{oli-split} \\
        \#401063403 & Sylow $2$-subgroup of $\Mt_{12} \times \Dih(16)$ & \cite[Theorem B]{oli-split} \\
        \#401094239 & Sylow $2$-subgroup of $\Mt_{12} \times \SDih(16)$ & \cite[Theorem B]{oli-split} \\
        \#753001860 & Sylow $2$-subgroup of $\Mt_{22} \times \Dih(8)$ & \cite[Theorem B]{oli-split} \\
        \#753002033 & Sylow $2$-subgroup of $\Jn_2 \times \Dih(8)$ & \cite[Theorem B]{oli-split} \\
        \#48504343996 & $\Dih(16) \times \Dih(8) \times \Dih(8)$ & \cite[Theorem C]{oli-split} \\
        \#48504344001 & $\SDih(16) \times \Dih(8) \times \Dih(8)$ & \cite[Theorem C]{oli-split} \\
        \#48760358022 & $\UT_3(4) \times \Dih(16)$ & \cite[Theorem B]{oli-split} \\
        \#48760358026 & $\UT_3(4) \times \SDih(16)$ & \cite[Theorem B]{oli-split} \\
    \end{tabular}
    \caption{List of $2$-groups $S$ of order $2^{10}$ such that every reduced fusion system $\calF$ on $S$ is decomposable. We also specify the reference proving the assertion for each $2$-group. \label{tbl:split-red}}
\end{table}

\begin{table}
    \centering 
    \begin{tabular}{c|c|c} 
        ID & Description & Reference \\
        \hline
        \#3513599 & $\SmallGroup(128, 36) \times \Dih(8)$ & \cite[Theorem B]{oli-split} \\
        \#699660708 & $\SmallGroup(128, 761) \times \Dih(8)$ & \cite[Theorem B]{oli-split} \\

        \#752631207 & $\SmallGroup(256, 4657) \times C_2^2$ & \cite[Proposition 3.6]{aov} \\
        \#752693769 & Sylow $2$-subgroup of $\G_2(7) \times C_2^2$ & \cite[Proposition 3.6]{aov} \\
        \#752693854 & $\SmallGroup(256, 5352) \times C_2^2$ & \cite[Proposition 3.6]{aov} \\
        \#753001877 & $\SmallGroup(128, 932) \times \Dih(8)$ & \cite[Theorem B]{oli-split} \\
        \#754063798 & Sylow $2$-subgroup of $\PSp_4(7) \times C_2^2$ & \cite[Proposition 3.6]{aov} \\
        \#754063803 & $\SmallGroup(256, 6662) \times C_2^2$ & \cite[Proposition 3.6]{aov}  \\
        \#754063822 & Sylow $2$-subgroup of $\Ly \times C_2^2$ & \cite[Proposition 3.6]{aov} \\
        \#754063836 & $\SmallGroup(256, 6666) \times C_2^2$ & \cite[Proposition 3.6]{aov} \\
        \#48452166346 & $\Dih(16) \times \Dih(16) \times C_2^2 $ & \cite[Theorem B]{oli-split} \\
        \#48452166408 & $\Dih(16) \times \SDih(16) \times C_2^2$ & \cite[Theorem B]{oli-split} \\
        \#48452166860 & $\SDih(16) \times \SDih(16) \times C_2^2$ & \cite[Theorem B]{oli-split} \\
        \#48452337463 & $(C_4 \wr C_2) \times \Dih(8) \times C_2^2$ & \cite[Theorem B]{oli-split} \\
        \#48504561856 & $\SDih(16) \times Q_8 \times Q_8$ & \cite[Theorem B]{oli-split} \\
        \#48760360910 & $\SmallGroup(64, 241) \times \Dih(16)$ & \cite[Theorem B]{oli-split} \\
        \#48760360923 & $\SmallGroup(64, 241) \times \SDih(16)$ & \cite[Theorem B]{oli-split} \\
        \#48760456815 & Sylow $2$-subgroup of $\Alt(10) \times C_2^3$ &  \cite[Proposition 3.6]{aov} \\
        \#48760456817 & Sylow $2$-subgroup of $\Mt_{22} \times C_2^3$ &  \cite[Proposition 3.6]{aov} \\
        \#48760456818 & $\SmallGroup(256, 26539) \times C_2^2$ &  \cite[Proposition 3.6]{aov} \\
        \#48760456827 & $\SmallGroup(128, 932) \times C_2^3$ &  \cite[Proposition 3.6]{aov} \\
        \#48760456841 & $\SmallGroup(256, 26547) \times C_2^2$ &  \cite[Proposition 3.6]{aov} \\
        \#48760456870 & Sylow $2$-subgroup of $\Jn_2 \times C_2^3$ &  \cite[Proposition 3.7]{aov} \\
        \#48760458108 & $\Dih(8) \times \Dih(32) \times C_2^2$ & \cite[Theorem B]{oli-split} \\
        \#48760458113 & $\Dih(8) \times \SDih(32) \times C_2^2$ & \cite[Theorem B]{oli-split} \\
        \#49487313828 & $\UT_4(2) \times C_2^4$ &  \cite[Proposition 3.8]{aov} \\
        \#49487313848 & Sylow $2$-subgroup of $\Mt_{12} \times C_2^4$ &  \cite[Proposition 3.6]{aov} \\
        \#49487315624 & $\Dih(16) \times \Dih(8) \times C_2^3$ & \cite[Theorem B]{oli-split} \\
        \#49487315627 & $\SmallGroup(32, 43) \times \Dih(8) \times C_2^2$ & \cite[Theorem B]{oli-split} \\
        \#49487315629 & $\SDih(16) \times \Dih(8) \times C_2^3$ & \cite[Theorem B]{oli-split} \\
    \end{tabular}
    \caption{List of $2$-groups $S$ of order $2^{10}$ that pass the tests in Proposition \ref{prp:2.2} but do not support reduced fusion systems. We also specify the reference proving the assertion for each $2$-group. \label{tbl:no-red}}
\end{table}

\begin{proof}
    If $S$ is dihedral or semidihedral, then by \cite[Proposition 4.3]{aov1} or \cite[Proposition 4.4]{aov1}, $\calF$ is isomorphic to the $2$-fusion system of $\PSL_2(q)$ or $\PSL_3(q)$ for appropriate odd $q$, and we are in case (a) or (b). If $S$ has class $2$, then by \cite{vb-class2}, we infer that there is no choice of $\calF$. Otherwise, it satisfies conditions \textbf{(a)}-\textbf{(i)} in Proposition \ref{prp:2.2}. We use GAP to find all such groups $S$ of order $2^{10}$. We test all $683 \ 875 \ 133$ groups of order $2^{10}$ in the GAP package \cite{GRPS1024} (cf. the remark at the end of the section for more information about the run). $69$ of these groups pass all the tests, as detailed in Table \ref{tbl:prog}. We denote by \#(-) the GAP identification number (using the \texttt{GRPS1024} package \cite{GRPS1024}). Table \ref{tbl:split-red} lists the $23$ groups that pass the tests and support reduced fusion systems, but every reduced fusion system on $S$ is decomposable. Table \ref{tbl:no-red} lists the $30$ groups that pass the tests but do not support reduced fusion systems. We shall consider the remaining $16$ cases below. The relevant fusion systems of finite simple groups are known to be simple by the main result of \cite{or-fsg}; simplicity of $\calF_{\Sol}(3)$ was proven in \cite[Theorem 7.1]{paper:li-simple}.

    \subsection*{\#714019} $S \cong (C_{16} \times C_{16}) \overset{-1,t}{\rtimes} C_2^2$. By \cite[Proposition 4.2(c)]{oli-srank4}, every reduced fusion system on $S$ is isomorphic to the fusion system of $\G_2(17)$.

    \subsection*{\#714067} $S \cong (C_{16} \times C_{16}) \overset{7,t}{\rtimes} C_2^2$. By \cite[Proposition 4.2(a)]{oli-srank4}, there are no reduced fusion systems on $S$.

    \subsection*{\#789236} $S$ is of type $\PSL_4(9)$. By Theorem \ref{thm:psl49}, every reduced fusion system on $S$ is isomorphic to the fusion system of $\PSL_4(9)$.
    
    \subsection*{\#789255, \#789263} $S \cong (C_8 \times C_8 \times C_2) \ldotp \Dih(8)$. By Theorem \ref{thm:psl49}, there are no reduced fusion systems on $S$.

    \subsection*{\#789759} $S \cong (Q_{32} \times_{C_2} Q_{32}) \overset{t}{\rtimes} C_2$. By \cite[Proposition 5.6]{oli-srank4}, every reduced fusion system on $S$ is isomorphic to the fusion system of $\PSp_4(17)$.

    \subsection*{\#789761} $S \cong (\SDih(32) \times_{C_2} \SDih(32)) \overset{t}{\rtimes} C_2$. By \cite[Proposition 5.6]{oli-srank4}, there are no reduced fusion systems on $S$.

    \subsection*{\#3213606, \#396977594, \#752916249} In each case, the group $S$ satisfies $|\mathfrak{P}(S)| = 2$. We let $E_1$ and $E_2$ be the groups lying in $\mathfrak{P}(S)$. Then both $E_i$ are characteristic in $S$. We appeal to GAP to deduce that some $E_i$ in each $S$ has no valid choice of $\Aut_\calF(E_i)$ for any saturated fusion system on $S$ with $E_i \in \calE(\calF)$. If $j := 3-i$, then it follows that $E_j \normalIn \calF$ for any saturated fusion system $\calF$ on $S$ by Lemma \ref{lm:weak-closure-to-normality}. Thus, $S$ does not support reduced fusion systems.

    \subsection*{\#7930677} $S$ is of type $\PSL_5(2)$. By \cite[Theorem 6.10]{ov}, every reduced fusion system on $S$ is isomorphic to the fusion system of $\PSL_5(2)$, $\Mt_{24}$, or $\He$.

    \subsection*{\#8381851} $S$ is of type $\PSU_5(2)$. By \cite[Theorem 4.10]{vb-rank2}, every reduced fusion system on $S$ is isomorphic to the fusion system of $\PSU_5(2)$.

    \subsection*{\#8829850} $S$ is of type $\Co_3$. By \cite[Theorem 7.8]{ov}, every reduced fusion system on $S$ is isomorphic to either $\calF_{\Sol}(3)$ or the fusion system of $\Co_3$. (If $\calF$ is isomorphic to the fusion system of $G \cong \Aut(\PSp_6(3))$, then $\foc(\calF) = S \cap [G, G] < S$ by the focal subgroup theorem \cite[Theorem 7.3.4]{gor07}.)
    
    \subsection*{\#752828023} Note that $S \cong C_2^2 \times \SmallGroup(256, 6331)$, where $\SmallGroup(256, 6331)$ is a Sylow $2$-subgroup of $C_2 \ldotp \Mt_{22}$, $(C_2 \ldotp \PSL_3(4)) \rtimes C_2$ and $\SL_4(5) / \langle \pm I \rangle$. We show that $O_2(\calF) \neq 1$ for any saturated fusion system $\calF$ on $S$. The notation we use here is based on the one in \cite[Theorem 5.1, $2^8\#6331$]{aov}.

    The group $S$ has two normal elementary abelian subgroups of order $2^7$. We label them $\bfV_1$ and $\bfV_2$. The subgroup $R := C_S(Z_2(S)) = \bfV_1 \bfV_2$ is an index $2$ subgroup of $S$. Let $x \in S \setminus R$ have order $2$. For $1 \leq i \leq 2$, we set $P_i := \bfV_i \langle x \rangle$ and $Q_i := N_S(P_i)$. Using GAP, we compute that
    \[\mathfrak{P}(S) = \{R, P_1^S, P_2^S, Q_1, Q_2\}.\]

    We let $\calF$ be a saturated fusion system on $S$. As $Z(S) = Z(Q_i)$, it follows that $O^{2'}(\Aut_\calF(Q_i))$ centralizes $Z(S)$. We next consider $P_i$.
    Suppose that $r\in O^{2'}(\Aut_\calF(P_i))$ centralizes $Z(P_i)$ and has odd order. Then $r$ normalizes the preimage in $P_i$ of $Z(P_i/\langle z\rangle)$ as $z$ ranges across the elements of $Z(P_i)$. Indeed, there is $z\in Z(P_i)$ such that the preimage in $Z(P_i/\langle z\rangle)$ contains $Z(P_i)$ with index $2$ and is contained in $\bfV_i$ with index $2$. Since $r$ also normalizes $Z(P_i)$ and $\bfV_i$, coprime action reveals that $r$ centralizes $P_i/Z(P_i)$ and so $r$ centralizes $P_i$. Thus, $r=1$ and $C_{O^{2'}(\Aut_\calF(P_i))}(Z(P_i))$ is a normal $2$-subgroup of $O^{2'}(\Aut_\calF(P_i))$ containing $\Inn(P_i)$. Assuming that $P_i \in \calE(\calF)$, we deduce that $C_{O^{2'}(\Aut_\calF(P_i))}(Z(P_i)) = \Inn(P_i)$. In other words, $O^{2'}(\Out_\calF(P_i))$ acts faithfully on $Z(P_i)$. We now appeal to Lemma \ref{lm:transvection} to infer that $O^{2'}(\Out_\calF(P_i)) \cong \Sym(3)$ as $[Z(P_i) : Z(S)] = 2$. Using GAP, we deduce that $|Z(P_i)| = 2^5$. Let $r \in O^{2'}(\Aut_\calF(P_i))$ have order $3$. By coprime action, it follows that
    \[Z(P_i) = Z_{P_i} \times [Z(P_i), r],\]
    where $Z_{P_i} := C_{Z(P_i)}(r)$ has order $2^3$. Since $[Z(P_i), S] \neq 1$ and $[Z(P_i) : Z(S)] = 2$, it follows that $Z_{P_i} \leq Z(S)$. If $P_i\not\in\calE(\calF)$ then we set $Z_{P_i}=Z(S)$.
    
    We observe that $R$ has exactly two elementary abelian subgroups of order $2^7$, $\bfV_1$ and $\bfV_2$. As $\bfV_i\normalIn S$, it follows that $\bfV_i$ is normalized by $\Aut_{\calF}(R)$ for $i\in\{1,2\}$. Since $\bfV_i$ is a maximal elementary abelian subgroup which is self-centralizing, $\Aut_{\calF}(R)/\Aut_{\bfV_i}(R)$ acts faithfully on $\bfV_i$. Indeed, $\Aut_{\calF}(R)$ acts on $\bfV_i/Z(R)$ and on $Z(R)$, where $|Z(R)|=2^5$. We observe that $[R, \bfV_i]\le Z(R)$ and $[R, \bfV_i]$ has order $2^3$. Then $[R, K]$ has order $4$ for any $Z(R)<K<\bfV_i$. We calculate that $K=C_{\bfV_i}(R/[R, K])$. If $r \in O^{2'}(\Aut_\calF(R))$ has odd order and centralizes $Z(R)$, then $r$ normalizes $[R, K]<Z(R)$ and so normalizes $K$. Since $\bfV_i/Z(R)$ has order $4$, we deduce that $r$ centralizes $\bfV_i/Z(R)$. Then, by coprime action, as $r$ has odd order, $r$ centralizes $\bfV_i$ and so $r$ is trivial. Hence, $\Inn(R)\le C_{\Aut_{\calF}(R)}(Z(R))\normalIn \Aut_{\calF}(R)$ and $C_{\Aut_{\calF}(R)}(Z(R))$ is a $2$-group. Therefore, if $R\in\calE(\calF)$ then $C_{\Aut_{\calF}(R)}(Z(R))=\Inn(R)$ and $\Out_{\calF}(R)$ acts faithfully on $Z(R)$. As above, we appeal to Lemma \ref{lm:transvection} to infer that $O^{2'}(\Out_\calF(R)) \cong \Sym(3)$ as $[Z(R) : Z(S)] = 2$. Using GAP, we deduce $|Z(R)| = 2^5$ so that, for $r \in O^{2'}(\Aut_\calF(R))$ of order $3$, we have
    \[Z(R) = Z_{R} \times [Z(R), r],\]
    where $Z_{R} := C_{Z(R)}(r)$ has order $2^3$. Since $[Z(R), S] \neq 1$ and $[Z(R) : Z(S)] = 2$, it follows that $Z_{R} \leq Z(S)$. If $R\not\in\calE(\calF)$ then we set $Z_{R}=Z(S)$.
    
    We set
    \[A := Z_R \cap Z_{P_1} \cap Z_{P_2}.\]
    As $Z_R$ and $Z_{P_i}$ have order at least $2^3$ and are contained inside $Z(S)$ of order $2^4$, it follows that $A \neq 1$. Then $A$ is a normal subgroup of $S$ that is normalized by $O^{2'}(\Aut_\calF(E))$ for every $E \in \calE(\calF)$. Using the same argument as given in the proof of Proposition \ref{prp:2.2}\textbf{(h)}, it follows that $O_2(\calF) \neq 1$ for every saturated fusion system $\calF$ on $S$. We conclude that $S$ cannot support reduced fusion systems.
    
    \subsection*{\#752828214} Note that $S \cong C_2^2 \times \SmallGroup(256, 6366)$, where $\SmallGroup(256, 6366)$ is a Sylow $2$-subgroup of $C_2 \ldotp \Jn_2$. Let $R := C_S(Z_2(S))$ and $T := C_S(Z_3(S)/Z(S))$. Then $\Out_S(R) \cong C_2$ and $\Out_S(T) \cong C_2^2$. We infer using GAP that 
    \[\mathfrak{P}(S) = \{R, T\}.\]
    
    Let $\calF$ be a saturated fusion system on $S$. We show that $O_2(\calF) \neq 1$. If $|\calE(\calF)| \leq 1$, then this follows immediately by applying Lemma \ref{lm:weak-closure-to-normality}. As such, we assume that $\calE(\calF) = \{R, T\}$. As $Z(T) = Z(S)$, we know that $O^{2'}(\Aut_\calF(T))$ normalizes $Z(S)$. Furthermore, since $\Out_S(T)$ centralizes $Z(S)$, $O^{2'}(\Aut_\calF(T))$ centralizes $Z(S)$. 
    
    If $H:=O^{2'}(\Aut_{\calF}(R))$ centralizes $Z(S)$, then as $Z(S)$ is normal in $\calF$ by Lemma \ref{lm:weak-closure-to-normality}, a contradiction. Thus, $\Aut_S(R) = C_{O^{2'}(\Aut_{\calF}(R))}(Z(S))$. Set $V:=Z(R)$ so that $|V|=2^5$. We calculate that $[V\colon Z(S)]=2$ and applying Lemma \ref{lm:transvection}, we deduce that $H/C_H(V)\cong \Sym(3)$. Let $r \in H\setminus C_{H}(V)$ be an odd order element such that $r C_{H}(V)$ has order $3$. Then $Q:=\langle r\rangle C_H(V)\normalIn H$. By coprime action, we know that
    \[V = C_{V}(r) \times [V, r]=C_V(Q)\times [V, Q].\]
    As $H/C_H(V) \cong \Sym(3)$, $[V\colon Z(S)]=2$ and $V$ has order $2^5$, it follows that $|C_{V}(Q)| = 2^3$. Moreover, $[S, V] \neq 1$ and $[V : C_V(S)] = 2$. Thus, the subgroup $A := C_{V}(Q)$ is central in $S$. In that case, $A$ is centralized by both $O^{2'}(\Aut_\calF(R))$ and $O^{2'}(\Aut_\calF(T))$. Using the same argument as given in the proof of Proposition \ref{prp:2.2}\textbf{(h)}, it follows that $O_2(\calF) \neq 1$. Thus, there are no reduced fusion systems on $S$.

    \subsection*{\#753001856} $S \cong (\Dih(8) \wr C_2) \times \Dih(8)$. By Theorem \ref{thm:alt14}, every reduced, indecomposable fusion system over $S$ is isomorphic to the fusion system of $\Alt(14)$ or $\Omega^-_8(3)$. (If $\calF$ is isomorphic to the fusion system of $\Alt(10) \times \Alt(6)$ or $\PSL_4(3) \times \Alt(6)$, then $\calF$ is decomposable.)
\end{proof}

\begin{theorem}
    Let $S$ be a $2$-group of order $\leq 2^{10}$. If $\calF$ is an exotic fusion system on $S$, then $\calF \cong \calF_{\Sol}(3)$.
\end{theorem}
\begin{proof}
    Let $\calF_0 := \red(\calF)$, which is a saturated fusion system supported on a section $Q$ of $S$. We know by \cite[Proposition 2.2]{aov1} that $\calF_0$ is a reduced fusion system. If $\calF_0$ is not exotic, then \cite[Corollary D]{bmor} implies that $\calF$ is not exotic, a contradiction. Thus, $\calF_0$ is a reduced, exotic fusion system. Appealing to \cite[Theorem B]{aov}, it follows that $|Q| = 2^{10}$, so that $Q = S$. 
    
    By \cite[Theorem C]{aov1}, we can write
    \[\calF_0 =  \calF_1 \times \dots \times \calF_n,\]
    where each $\calF_i$ is reduced and indecomposable. Let $\calF_i$ be defined on the $2$-group $Q_i$ for $1 \leq i \leq n$. If $n \geq 2$, then each $Q_i$ satisfies $|Q_i| \leq 2^9$. In that case, \cite[Theorem A]{aov} reveals that each $\calF_i$ is realized by some finite (simple) group. But then $\calF_0$ is realized by some finite group as well, a contradiction. We deduce that $n = 1$.

    We have now shown that $\calF_0$ is a reduced, indecomposable fusion system on $S$ that is also exotic. Using Theorem \ref{thm:main}, we infer that $\red(\calF) = \calF_0 \cong \calF_{\Sol}(3)$. As $\Aut(S)$ is a $2$-group (see \cite[Lemma 7.4(f)]{ov}) and $\hyp(\calF) = S$, we conclude that $\calF = O^{2'}(\calF) = \red(\calF) \cong \calF_{\Sol}(3)$.
\end{proof}

We end this section with some remarks about the algorithm. The precise version of code is given in GitHub repository of the \texttt{FusionSystems} package \cite{PACKAGE}, in the branch \texttt{210}. The code was run at the University of Manchester cluster CSF3. This was broken down into $4$ tasks as follows:
\begin{enumerate}
    \item \texttt{task1} handled groups $\#1$ to $\#8900000$, which include all groups of $2$-class $\geq 3$ and rank $\leq 4$;
    \item \texttt{task2} handled groups $\#387400001$ to $\#754100000$, which include all groups of $2$-class $\geq 3$ and rank $5$;
    \item \texttt{task3} handled groups $\#48452000001$ to $\#48760500000$, which include all groups of $2$-class $\geq 3$ and rank $6$; and
    \item \texttt{task4} handled groups $\#49487311928$ to $\#49487367275$, which include all groups of $2$-class $\geq 3$ and rank $\geq 7$.
\end{enumerate}
This was run in $6842$ jobs, where all jobs except for the one in \texttt{task4} considered $100 \ 000$ groups of order $2^{10}$ at once. Note that the number here is more than the $683.9$ million groups in \cite{GRPS1024} for rounding purposes; the excess groups (of $2$-class $2$) have been excluded from all data. Each job was run on Haswell nodes and as a $1$-core batch job, with 5GB RAM. The jobs were run in parallel; the maximum number of jobs that were run at the same time was $144$. On average, a job took around $3$ hours to run. The log data can be found in the Zenodo repository \cite{zenodo}. We also ran the tests in \cite{aov} on the groups involved in \texttt{task1}, which took around $8$ hours to test $10 \ 000$ groups on average. Table \ref{tbl:C0} lists some statistical aggregates about the number of subgroups that we check when constructing the set $\mathfrak{T}_0 := \{C_S(x) \mid x \in S \text{ an involution}\}$.

\begin{table}
    \centering
    \begin{tabular}{|c|c|}
        \hline
        Mean & $5.66$ \\
        \hline
        Median & $5$ \\
        \hline
        Mode & $3$ \\
        \hline
        Maximum & $136$ \\
        \hline
    \end{tabular}
    \caption{Statistical aggregates for the number of subgroups inside $\mathfrak{T}_0 = \{C_S(x) \mid x \in S \textrm{ an involution}\}$ for some group $S$ of order $2^{10}$, up to $S$-conjugacy. This set is constructed for $667 \ 815 \ 096$ $2$-groups of class $\geq 3$ (see Table \ref{tbl:prog}). Note that this count includes the group $S$. \label{tbl:C0}}
\end{table}

\section{Fusion systems on a Sylow \texorpdfstring{$2$}{2}-subgroup of \texorpdfstring{$\PSL_4(9)$}{PSL4(9)}} \label{sec:l49}

In this section, we classify all reduced fusion systems on a Sylow $2$-subgroup $S$ of $\PSL_4(9)$. Let $R := C_S(\Omega_1(Z_2(S)))$. Then $|S|=2^{10}$ and $|R|=2^9$. There are three $2$-groups of order $2^{10}$ that pass the tests in Proposition \ref{prp:2.2} that are a split extension of $R$ by $C_2$, including the group $S$. We further show that the other two groups do not support any reduced fusion systems.

We now provide a presentation of $R$ and define the three choices of $S$. We set $R := \langle a, b, c, x, y \rangle$, where $A := \langle a, b, c \rangle \cong C_2 \times C_8 \times C_8$, $x^2 = y^2 = 1$, $[x,y] = ab^2c^{-2}$, and 
\begin{align*}
    a^x &= ac^4, & b^x &= ab^{-1}c^{-2}, & c^x &= c^{-1}, \\
    a^y &= ab^4, & b^y &= b^3, & c^y &= ab^2c^{-1}.
\end{align*}
For $1 \leq i \leq 3$, we set $S_i := \langle R, z \rangle$, where $z^2 = 1$, and 
\[\begin{cases}
    \begin{array}{lllllr}
        a^z = a, & b^z = ac^3, & c^z = ab^3, & [x,z] = yxab, & [y,z] = c^{-1}yx^a, & i = 1 \\
        a^z = a, & b^z = ab^4c^{-3}, & c^z = ab^{-3}c^4, & [x,z] = xyba, & [y,z] = aycxa, & i = 2 \\
        a^z = a, & b^z = ac^3, & c^z = ab^3, & [x,z] = axyb, & [y,z] = c^{-1}yx^b, & i = 3.
    \end{array} 
\end{cases}\]
Then $S_i/A \cong \Dih(8)$, with
\begin{align*}
    S_1 &\cong \SmallGroup(1024, 789236), \\
    S_2 &\cong \SmallGroup(1024, 789255), \\
    S_3 &\cong \SmallGroup(1024, 789263).
\end{align*}
We further note that $S_1$ and $S_2$ split over $A$, but $S_3$ does not split over $A$. The group $S_1$ is isomorphic to a Sylow $2$-subgroup of $\PSL_4(9)$. Furthermore, $\Aut(S_i)$ is a $2$-group for each $1 \leq i \leq 3$.

We note that $R = C_{S_i}(\Omega_1(Z_2(S_i)))$ for each $1\leq i\leq 3$. We define the subgroups $E_{i,j} \leq S_i$ for $1 \leq j \leq 3$ as follows:
\begin{table}[H]
    \centering
    \resizebox{\textwidth}{!}{\begin{tabular}{lll}
        $E_{i,1} := \langle a, b^4, (bc^{-1})^2, x, z \rangle$, & & $E_{i,2} := \langle a, b^4, (bc^{-1})^2, y, z \rangle$, \\
        $E_{1,3} := \langle a, bc^{-1}, b^4, (xy)^2, z, xyc \rangle$, & $E_{2,3} := \langle a, bc, b^4, (xy)^2, z, ycx \rangle$, & $E_{3,3} := \langle a, bc^{-1}, b^4, (xy)^2, z, xyc \rangle$.
    \end{tabular}}
\end{table}
\noindent Then $|E_{i,j}| = 2^7$ and $[N_{S_i}(E_{i,j}) : E_{i,j}] = 2$. Using GAP, we infer that
\[\mathfrak{P}(S_i) \subseteq \{R, E_{i,1}^{S_i}, E_{i,2}^{S_i}, E_{i,3}^{S_i}\}.\]
Moreover, $\Aut(E_{2,1})$, $\Aut(E_{3,1})$ and $\Aut(E_{3,2})$ are $2$-groups.

We define the subgroups $\bfW_{i,j} := E_{i,3} \cap E_{i,j}$ for $1 \leq j \leq 2$. Then $\bfW_{i,j} \cong C_4 \circ 2^{1+4}_+ \cong C_4 \circ 2^{1+4}_- \cong \SmallGroup(64, 266)$. Moreover, we set
\begin{align*}
    N_{i,1} := N_{S_i}(\bfW_{i,1}) &= \langle a, bc, c^2, x, z \rangle, & N_{i,2} := N_{S_i}(\bfW_{i,2}) &= \langle a, bc, c^2, y, z \rangle.
\end{align*}
Then $N_{i,j}/\bfW_{i,j} \cong \Dih(8)$. The subgroups $E_{i,j}^{N_{i,j}}$ and $E_{i,3}^{N_{i,j}}$ contain $\bfW_{i,j}$ and are contained in $N_{S_i}(\bfW_{i,j})$, with $|E_{i,j}^{N_{i,j}}| = 2 = |E_{i,3}^{N_{i,j}}|$.

\begin{lemma} \label{lm:l49-wi-norm}
    Let $\calF$ be a saturated fusion system on $S_i$. For $1 \leq j \leq 2$,
    \begin{enumerate}
        \item if $E_{i,j} \in \calE(\calF)$, then $\Aut_\calF(E_{i,j})$ normalizes $\bfW_{i,j}$;
        \item if $E_{i,3} \in \calE(\calF)$, then $\Aut_\calF(E_{i,3})$ normalizes $\bfW_{i,j}$.
    \end{enumerate}
\end{lemma}
\begin{proof}
    We note that $E_{i,j}$ has a unique subgroup of the form $C_4 \circ 2^{1+4}_+$ for $1 \leq j \leq 2$. This implies that $\Aut(E_{i,j})$ normalizes $\bfW_{i,j}$. On the other hand, $E_{i,3}$ has two maximal subgroups of the form $C_4 \circ 2^{1+4}_+$. As such, any $r \in \Aut_\calF(E_{i,3})$ of odd order normalizes $\bfW_{i,j}$ for $1 \leq j \leq 2$. Moreover, $N_{S_i}(E_{i,3})$ normalizes $\bfW_{i,j}$. Since $\Aut_{S_i}(E_{i,3})$ is a Sylow $2$-subgroup of $\Aut_\calF(E_{i,3})$, we conclude that $\Aut_\calF(E_{i,3})$ normalizes $\bfW_{i,j}$.
\end{proof}

\begin{lemma} \label{lm:l49-wi-rad}
    Let $\calF$ be a saturated fusion system on $S_i$. Then the subgroup $\bfW_{i,j}$ is fully $\calF$-normalized. Moreover, if $O_2(N_\calF(\bfW_{i,j})) = \bfW_{i,j}$, then $O^{2'}(\Out_\calF(\bfW_{i,j})) \cong \Sym(3) \wr C_2$ and $\calE(N_\calF(\bfW_{i,j})) = \{E_{i,j}^{N_{i,j}}, E_{i,3}^{N_{i,j}}\}$.
\end{lemma}
\begin{proof}
    Since $z \in \bfW_{i,j}$, we infer that $R$ does not contain $\bfW_{i,j}$. As such, $N_{S_i}(\bfW_{i,j})$ is not contained in any $E \in \calE(\calF)$. Then \cite[Lemma 1.16(a)]{oli-srank4} reveals that $\bfW_{i,j}$ is fully $\calF$-normalized. 
    
    As $\bfW_{i,j} \cong C_4 \circ 2^{1+4}_+$, we deduce that $\Out(\bfW_{i,j}) \cong C_2 \times \Sym(6)$. Since $\Out_{S_i}(\bfW_{i,j}) \cong \Dih(8)$, if $O_2(N_\calF(\bfW_{i,j})) = \bfW_{i,j}$, we have the following choices for $O^{2'}(\Out_\calF(\bfW_{i,j}))$ -- $\Sym(3) \wr C_2$,  $\Sym(5)$ and $\Alt(6)$. If $O^{2'}(\Out_\calF(\bfW_{i,j}))$ is not isomorphic to $\Sym(3) \wr C_2$, there exists some $T \in \calE(N_\calF(\bfW_{i,j}))$ of order $2^8$ containing $\bfW_{i,j}$. By the Alperin-Goldschmidt Theorem, and noting that $\Aut_{\calF}(S_i)=\Inn(S_i)$, $T$ is contained in some $\calF$-essential subgroup $E$. As $|T| = 2^8$, we must have that $E = R$. But we know that $\bfW_{i,j} \leq T$ is not contained in $R$, which yields a contradiction. We conclude that $O^{2'}(\Out_\calF(\bfW_{i,j})) \cong \Sym(3) \wr C_2$. As $\bfW_{i,j}$ is fully $\calF$-normalized, we infer by the Extension Axiom that $\calE(N_\calF(\bfW_{i,j})) = \{E_{i,j}^{N_{i,j}}, E_{i,3}^{N_{i,j}}\}$.
\end{proof}

\begin{lemma} \label{lm:l49-e3-sym3}
    Let $\calF$ be a saturated fusion system on $S_i$. If $E_{i,3} \in \calE(\calF)$, then $[O^{2'}(\Aut_{\calF}(E_{i,3})), E_{i,3}] \leq Z_2(E_{i,3})$ and $Z_2(E_{i,3})/Z(E_{i,3}) \Phi(E_{i,3})$ is a natural $O^{2'}(\Out_\calF(E_{i,3})) \cong \Sym(3)$-module.
\end{lemma}
\begin{proof}
    We have the chain of characteristic subgroups of $E_{i,3}$:
    \[\Phi(E_{i,3}) < Z(E_{i,3})\Phi(E_{i,3}) < Z_2(E_{i,3}) < Z_2(E_{i,3}) C_{E_{i,3}}(Z_2(E_{i,3})) < E_{i,3},\]
    where $[Z(E_{i,3})\Phi(E_{i,3}) : \Phi(E_{i,3})] = 2$ and $[E_{i,3} : Z_2(E_{i,3})] = 4$. It follows by coprime action that odd order elements of $O^{2'}(\Aut_\calF(E_{i,3}))$ centralize $E_{i,3}/Z_2(E_{i,3})$ and $Z(E_{i,3})\Phi(E_{i,3})/\Phi(E_{i,3})$. Applying coprime action again, we infer that $O^{2'}(\Out_\calF(E_{i,3}))$ acts faithfully on $Z_2(E_{i,3})/Z(E_{i,3})\Phi(E_{i,3})$ of order $2^2$. Thus, $Z_2(E_{i,3})/Z(E_{i,3})\Phi(E_{i,3})$ is a natural module for $O^{2'}(\Out_\calF(E_{i,3})) \cong \Sym(3)$.
\end{proof}

\begin{theorem} \label{thm:psl49}
    Let $\calF$ be a reduced fusion system on $S_i$. Then $i = 1$, and $\calF$ is isomorphic to the fusion system of $\PSL_4(9)$.
\end{theorem}
\begin{proof}
    Let $\calF$ be a reduced fusion system on $S_i$. If $\calE(\calF) \subseteq \{R\}$, then it is clear that $O_2(\calF) \neq 1$ by Lemma \ref{lm:weak-closure-to-normality}. We deduce that there exists some $E \in \calE(\calF)$ with $|E| = 2^7$. We may replace $E$ by some $S_i$-conjugate so that $E \cap E^t = \bfW_{i,j}$, for some $t \in S_i$ and $1 \leq j \leq 2$. Then Lemma \ref{lm:l49-wi-norm} reveals that $O^{2'}(\Aut_\calF(E))$ and $O^{2'}(\Aut_\calF(E^t))$ normalize $\bfW_{i,j}$. This implies that 
    \[\bfW_{i,j} \leq O_2(N_\calF(\bfW_{i,j})) \leq E \cap E^t \leq \bfW_{i,j},\]
    so that $O_2(N_\calF(\bfW_{i,j})) = \bfW_{i,j}$. In particular, $O^{2'}(\Out_\calF(\bfW_{i,j})) \cong \Sym(3) \wr C_2$ by Lemma \ref{lm:l49-wi-rad}, and $E_{i,3} \in \calE(\calF)$. Since $E_{i,3} \cap E_{i,3}^s = \bfW_{i,3-j}$ for some $s \in {S_i} \setminus N_{i,j}$, we deduce that $O_2(N_\calF(\bfW_{i,3-j})) = \bfW_{i,3-j}$. It follows by Lemma \ref{lm:l49-wi-rad} and the Alperin-Goldschmidt Theorem that $\calE(\calF)$ contains $E_{i,1}$, $E_{i,2}$ and $E_{i,3}$. In particular, $i = 1$.

    Assume now that $\calE(\calF) = \{E_{1,1}^{S_1}, E_{1,2}^{S_1}, E_{1,3}^{S_1}\}$. By Lemma \ref{lm:l49-wi-norm}, we infer that $O^{2'}(\Aut_\calF(E_{1,j}))$ and $O^{2'}(\Aut_\calF(E_{1,3}))$ normalize $\bfW_{1,j}$. As $\Omega_1(Z(\bfW_{1,1})) = \Omega_1(Z(\bfW_{1,2})) = Z(S_1)$, we deduce that $Z(S_1) \normalIn \calF$ using Lemma \ref{lm:weak-closure-to-normality}. Thus, $\calF$ cannot be reduced.

    We have now found that if $\calF$ is a reduced fusion system on $S_1$, then $\calE(\calF) = \{R, E_{1,1}^{S_1}, E_{1,2}^{S_1}, E_{1,3}^{S_1}\}$. Using GAP, we compute that there is at most one saturated fusion system $\calF$ on $S_1$ satisfying this property, up to $\Aut(S_1)$-conjugacy (see \cite{zenodo}). As $\calG := \calF_{S_1}(\PSL_4(9))$ gives rise to a saturated fusion system on $S_1$ satisfying $\calE(\calG) = \{R, E_{1,1}^{S_1}, E_{1,2}^{S_1}, E_{1,3}^{S_1}\}$, we conclude that $\calF$ and $\calG$ are isomorphic. 
\end{proof}

We remark that $\Sym(3) \wr C_2$ is isomorphic to $\SO^+_4(2)$. Indeed, if $\calF$ is the fusion system of $\PSL_4(9)$ on $S_1$, then we see that $\Out_\calF(\bfW_{1,j}) \cong \Sym(3) \wr C_2$ preserves a subgroup isomorphic to $2^{1+4}_+$ for $1 \leq j \leq 2$. One can check that there is no normal subgroup of $N_{S_2}(\bfW_{2,1})$, $N_{S_3}(\bfW_{3,1})$ and $N_{S_3}(\bfW_{3,2})$ isomorphic to $2^{1+4}_+$. This partly explains why $S_1$ supports reduced fusion systems, but $S_2$ and $S_3$ do not.

\section{Fusion systems on a Sylow \texorpdfstring{$2$}{2}-subgroup of \texorpdfstring{$\Alt(14)$}{Alt(14)}} \label{sec:a14}
In this section, we classify all reduced fusion systems on a Sylow $2$-subgroup $S$ of $\Alt(14)$, which is isomorphic to $(\Dih(8) \wr C_2) \times \Dih(8)$. Then $S$ has order $2^{10}$ and supports many saturated fusion systems $\calF$ with $O_2(\calF) = 1$, including:
\begin{enumerate}
    \item $\calG_1 := \calF_S(\Alt(6) \wr C_2 \times \Alt(6))$;
    \item $\calG_2 := \calF_S(\Sym(12))$;
    \item $\calG_3 := \calF_S(\SO_7(3))$;
    \item $\calG_4 := \calF_S(\Alt(10) \times \Alt(6))$;
    \item $\calG_5 := \calF_S(\PSL_4(3) \times \Alt(6))$;
    \item $\calG_6 := \calF_S(\Alt(14))$; and
    \item $\calG_7 := \calF_S(\Omega^-_8(3))$.
\end{enumerate}
The fusion systems $\calG_1$, $\calG_2$ and $\calG_3$ have a normal subsystem of index $2$. The fusion systems $\calG_4$ and $\calG_5$ are reduced but decomposable, while $\calG_6$ and $\calG_7$ are both reduced and indecomposable. We show that any reduced fusion system on $S$ is isomorphic to $\calG_i$ for $4 \leq i \leq 7$. 

We note that the work in this section has overlap with the PhD thesis of Yuanhao Tan at the University of Birmingham \cite{Yuanhao}, wherein fusion systems supported on $2$-groups of order $2^{10}$ which contain an abelian subgroup which is centric and radical are classified. All four reduced systems in Theorem~\ref{thm:alt14} have such a subgroup.

Let
\begin{align*}
    D_1 &:= \langle x_1, x_2 \mid x_1^2 = x_2^4 = 1, x_2^{x_1} = x_2^{-1}\rangle \cong \Dih(8), \\
    D_2 &:= \langle y_1, y_2 \mid y_1^2 = y_2^4 = 1, y_2^{y_1} = y_2^{-1}\rangle \cong \Dih(8), \\
    D_3 &:= \langle z_1, z_2 \mid z_1^2 = z_2^4 = 1, z_2^{z_1} = z_2^{-1}\rangle \cong \Dih(8).
\end{align*}
We set 
\[S := \langle D_1, D_2, D_3, a \mid a^2 = 1, x_i^a = y_i, y_i^a = x_i, z_i^a=z_i, [x_i, y_j]=[y_i, z_j]=[x_i, z_j]=1 \rangle.\]
Then $S \cong (\Dih(8) \wr C_2) \times \Dih(8)$. We verify using GAP that $\Aut(S)$ is a $2$-group. Moreover, we have subgroups:
\begin{itemize}
    \item $E_1 := \langle x_1, x_2, y_1, y_2, z_1, z_2 \rangle \cong \Dih(8) \times \Dih(8) \times \Dih(8)$;
    \item $E_2 := \langle x_1, x_2, y_1, y_2, a, z_1, z_2^2 \rangle \cong (\Dih(8) \wr C_2) \times C_2^2$;
    \item $E_3 := \langle x_1, x_2, y_1, y_2, a, z_1z_2, z_2^2 \rangle \cong (\Dih(8) \wr C_2) \times C_2^2$;
    \item $E_4 := \langle x_1, x_2^2, y_1, y_2^2, x_2y_2, a, z_1, z_2 \rangle \cong (C_2^4 \rtimes C_2^2) \times \Dih(8)$;
    \item $E_5 := \langle x_1x_2^{-1}, x_1y_1, x_2y_2, a, z_1, z_2 \rangle \cong (C_2^4 \rtimes C_2^2) \times \Dih(8)$;
    \item $E_6 := \langle x_1, x_2^2, y_1, y_2, z_1, z_2 \rangle \cong \Dih(8)^2 \times C_2^2$;
    \item $E_7 := \langle x_1x_2, x_2^2, y_1, y_2, z_1, z_2 \rangle \cong \Dih(8)^2 \times C_2^2$;
    \item $E_8 := \langle x_1, x_2^2, y_1, y_2^2, a, z_1, z_2 \rangle \cong (C_2^4 \rtimes C_2) \times \Dih(8)$;
    \item $E_9 := \langle x_1x_2, x_2^2, y_1y_2, y_2^2, a, z_1, z_2 \rangle \cong (C_2^4 \rtimes C_2) \times \Dih(8)$.
\end{itemize}
The subgroups $E_i$ are maximal in $S$ for $1 \leq i \leq 5$. On the other hand, $[S : E_i] = 4$ for $6 \leq i \leq 9$. Moreover, $N_S(E_6) = N_S(E_7) = E_1$, $N_S(E_8) = E_4$ and $N_S(E_9) = E_5$. We use GAP to compute that 
\[\mathfrak{P}(S) = \{E_1, E_2, E_3, E_4, E_5, E_6^S, E_7^S, E_8^S, E_9^S\}.\]

\begin{proposition} \label{prp:a14-dec}
    Let $\calF$ be a reduced fusion system on $S$ such that $E_1 \not\in \calE(\calF)$. Then $\calF$ is isomorphic to the fusion system of $\Alt(10) \times \Alt(6)$ or $\PSL_4(3) \times \Alt(6)$.
\end{proposition}
\begin{proof}
    The group $S$ has two direct factors $P_1 := \langle D_1, D_2, a \rangle$ and $P_2 := D_3$. We apply \cite[Theorem 6.2]{oli-split} to show that $\calF \cong \calF_1 \times \calF_2$, for (reduced) fusion systems $\calF_i$ on $P_i$. It suffices to show that for any $E \in \calE(\calF)$ or $E = S$, if $P_2 \leq E$, then $\Aut_\calF(E)$ normalizes $Z(P_2)$. We note that the choices of $E$ are: $S$, $E_1$, $E_4$, $E_5$, $E_6$, $E_7$, $E_8$ and $E_9$.

    We note that $Z(E_4) = Z(E_5) = Z(S)$. As $[S, Z(S)] = 1$, it follows that $[O^{2'}(\Aut_\calF(E_i)), Z(E_i)] = 1$ for $4 \leq i \leq 5$, so that $O^{2'}(\Aut_\calF(E_i))$ centralizes $Z(E_i)$. Since $Z(P_2) \leq Z(S)$, we infer that $O^{2'}(\Aut_\calF(E_i))$ centralizes $Z(P_2)$ . If $6 \leq i \leq 7$, then $[N_S(E_i), E_i'] = 1$. Using the same argument as above, it follows that $O^{2'}(\Aut_\calF(E_i))$ centralizes $E_i'$. Thus, $O^{2'}(\Aut_\calF(E_i))$ normalizes $Z(P_2) = P_2'$ for $6 \leq i \leq 7$. Moreover, for $8 \leq i \leq 9$, we see that $Z(P_2) = J(E_i)' \leq Z(S)$. Thus, $O^{2'}(\Aut_\calF(E_i))$ centralizes $Z(P_2)$ as well.
    
    We have shown that for any $E \in \calE(\calF)$, if $P_2 \leq E$, then $O^{2'}(\Aut_\calF(E))$ normalizes $Z(P_2)$. By the Frattini Argument, we can write
    \[\Aut_\calF(E_i) = \langle O^{2'}(\Aut_\calF(E_i)), N_{\Aut_\calF(E_i)}(\Aut_S(E_i)) \rangle.\]
    By the Extension Axiom, it follows that any map $\alpha \in N_{\Aut_\calF(E_i)}(\Aut_S(E_i))$ has an extension $\hat{\alpha} \in \Aut_\calF(N_S(E_i))$. If $4 \leq i \leq 5$, then $N_S(E_i) = S$. As $\Aut(S)$ is a $2$-group, we deduce that $\Aut_\calF(S) = \Inn(S)$, and so $N_{\Aut_\calF(E_i)}(\Aut_S(E_i)) = \Aut_S(E_i)$. Thus, $Z(P_2)$ is normalized by $\Aut_\calF(E_4)$ and $\Aut_\calF(E_5)$. As $E_1 \not\in \calE(\calF)$ and $N_S(E_i) = E_1$ for $6 \leq i \leq 7$, a similar argument shows that $\Aut_\calF(E_i)$ again normalizes $Z(P_2)$. Finally, we note that $N_S(E_8) = E_4$ and $N_S(E_9) = E_5$, so we further deduce that $Z(P_2)$ is $\Aut_\calF(E_i)$-invariant. 
    
    We now appeal to \cite[Theorem 6.2]{oli-split} to infer that $\calF \cong \calF_1 \times \calF_2$, for reduced fusion systems $\calF_i$ on $P_i$. By \cite[Theorem 4.3]{aov}, we know that $\calF_1$ is isomorphic to the fusion system of $\Alt(10)$ or $\PSL_4(3)$. Moreover, $\calF_2$ is isomorphic to the fusion system of $\Alt(6)$ by \cite[Example 2.7]{ako}, and the result follows.
\end{proof}

\begin{lemma} \label{lm:a14-e1}
    Let $\calF$ be a saturated fusion system on $S$. If $E_1 \in \calE(\calF)$, then there are elementary abelian subgroups $\bfV_1,\bfV_2$ of order $2^6$ which are $\Aut_{\calF}(E_1)$-invariant. Moreover, $E_1/\bfV_1$, $E_1/\bfV_2$, $\bfV_1/Z(E_1)$ and $\bfV_2/Z(E_1)$ are $\F_2$-permutation modules for $\Out_\calF(E_1) \cong \Sym(3)$, and $E_6, E_7 \not\in \calE(\calF)$.
\end{lemma}
\begin{proof}
By the Krull--Remak--Schmidt theorem \cite[1.6.18.ii, 2.4.8]{Suz}, $\Aut(E_1)$ permutes $D_iZ(E_1)$. Let $K$ be the kernel of the action of $\Aut(E_1)$ on $D_iZ(E_1)$. Then the elements of $K$ fix $D_1Z(E_1)$. As such, $K$ fixes the coset in $D_1Z(E_1)/Z(E_1)\cong D_1/Z(D_1)$ consisting of elements of order $4$. Since $D_1Z(E_1)/Z(E_1)$ is elementary abelian of order $4$, and elements of $K$ fix a non-trivial element in $D_1Z(E_1)/Z(E_1)$, we see that $[K\colon C_{K}(D_1Z(E_1)/Z(E_1))]\leq 2$. Thus, $K$ is a normal $2$-subgroup of $\Aut(E_1)$, with $\Aut(E_1)/K\cong \Sym(3)$. Since $E_1$ is $\calF$-essential, we deduce that $\Out_{\calF}(E_1)\cong \Sym(3)$. We observe that $\Aut_S(E_1)$ fixes $D_3$ in this action.

By construction, both $Z(E_1)$ and $E_1/Z(E_1)$ are composed of $\F_2$-permutation modules for $\Out_{\calF}(E_1)$. Thus, $Z(E_1)=Z_1\times Z_2$ where $Z_1:=[Z(E_1), \Aut_{\calF}(E_1)]$ is a natural $\Sym(3)$-module and $Z_2:=C_{Z(E_1)}(\Aut_{\calF}(E_1))$ has order $2$. Moreover, $E_1/Z(E_1)=Q_1\times Q_2\times Q_3$ where both $Q_1$ and $Q_2$ are natural $\Sym(3)$-modules, and $Q_3$ is elementary abelian of order $4$ and is centralized by $\Aut_{\calF}(E_1)$.

We now let $\bfV_1$ be the closure under $O^{2'}(\Aut_{\calF}(E_1))$ of an elementary abelian subgroup of $D_1$ of order $4$. Then $\bfV_1$ is elementary abelian of order $2^6$. Furthermore, both $E_1/\bfV_1$ and $\bfV_1/Z(E_1)$ are $\F_2$-permutation modules for $\Out_{\calF}(E_1)$. Since an $\F_2$-permutation module for $\Sym(3)$ is a direct sum of a natural $\Sym(3)$-module and a trivial module, the first statement holds for $\bfV_1$. A similar argument holds by defining $\bfV_2$ to be the closure of the other elementary abelian subgroup of $D_1$ of order $4$. We remark that $\bfV_1$ and $\bfV_2$ are the only two elementary abelian subgroups of order $2^6$ that are $O^{2'}(\Aut_\calF(E_1))$-invariant. As $\Aut_S(E_1)$ is a Sylow $2$-subgroup of $\Aut_\calF(E_1)$, we conclude that $\bfV_1$ and $\bfV_2$ are normalized by $\Aut_\calF(E_1)$.

Note that $E_6$ is a maximal subgroup of $E_1$. Indeed, $E_6$ contains $D_2$ and $D_3$. As such, if $E_1$ is essential in $\calF$, then there is an $\alpha\in \Aut_{\calF}(E_1)$ with $D_1D_2\le E_6\alpha$. As $S'\le Z(E_1)D_1D_2$, we deduce that $E_6\alpha\normalIn S$. This implies that $E_6$ is not fully $\calF$-normalized. In particular, $E_6\not\in\calE(\calF)$. A similar argument holds for $E_7$.
\end{proof}

The group $S$ has eight subgroups of order $2^6$ that are elementary abelian $\bfV_i$ for $1 \leq i \leq 8$. Each $\bfV_i$ is normal in $E_1$. The action of $a \in S$ fixes four $\bfV_i$, while permuting the remaining four $\bfV_i$ in two orbits of length $2$. Then, possibly exchanging $\calF$ for the isomorphic fusion system $\calF^\alpha$ where $\alpha\in \Aut(S)$, we may fix
\begin{align*}
    \bfV_1 &:= \langle x_1, x_2^2, y_1, y_2^2, z_1, z_2^2 \rangle, \\
    \bfV_2 &:= \langle x_1x_2, x_2^2, y_1y_2, y_2^2, z_1z_2, z_2^2 \rangle, 
\end{align*}
so that they are invariant under $\Aut_\calF(E_1)$ as shown in Lemma \ref{lm:a14-e1}. We see that $\bfV_1$ is also contained inside $E_2, E_4, E_6$ and $E_8$, while $\bfV_2$ is contained inside $E_3, E_5, E_7$ and $E_9$.

\begin{lemma} \label{lm:a14-e4}
    Let $\calF$ be a saturated fusion system on $S$. 
    \begin{enumerate}
        \item If $E_4 \in \calE(\calF)$, then $O^{2'}(\Out_\calF(E_4)) \cong \Sym(3)$ and $E_8 \not\in \calE(\calF)$.
        \item If $E_5 \in \calE(\calF)$, then $O^{2'}(\Out_\calF(E_5)) \cong \Sym(3)$ and $E_9 \not\in \calE(\calF)$.
    \end{enumerate}
\end{lemma}
\begin{proof}
    As $E_4 = \langle x_1, x_2^2, y_1, y_2^2, x_2y_2, a, z_1, z_2 \rangle \cong (C_2^4 \rtimes C_2^2) \times \Dih(8)$, we infer that
    \[J(E_4) = \langle x_1, x_2^2, y_1, y_2^2, z_1, z_2 \rangle \cong C_2^4 \times \Dih(8).\]
    Then
    \[[S, J(E_4)] = \langle [E_1, J(E_4)], [a, J(E_4)] \rangle = \langle E_1', [a, J(E_4)] \rangle \leq \Phi(E_4).\]
    We deduce that $O^{2'}(\Out_\calF(E_4))$ acts faithfully on $E_4/J(E_4)$ of order $2^2$ by coprime action. It follows that $E_4/J(E_4)$ is a natural module for $O^{2'}(\Out_\calF(E_4)) \cong \Sym(3)$. As $J(E_4)< E_8<E_4$, if $E_4 \in \calE(\calF)$, then we deduce that $E_8$ is $\calF$-conjugate to the preimage in $S$ of $Z(S/J(E_4))$. Since $N_S(E_8)=E_4<S$, $E_8$ is then not fully $\calF$-normalized. In particular, we must have that $E_8 \not\in \calE(\calF)$. A similar argument proves (2).
\end{proof}

\begin{lemma} \label{lm:a14-e2}
    Let $\calF$ be a saturated fusion system on $S$.
    \begin{enumerate}
        \item If $E_2 \in \calE(\calF)$, then $Z(E_2)\Phi(E_2)/\Phi(E_2)$ is a natural module for $O^{2'}(\Out_\calF(E_2)) \cong \Sym(3)$.
        \item If $E_3 \in \calE(\calF)$, then $Z(E_3)\Phi(E_3)/\Phi(E_3)$ is a natural module for $O^{2'}(\Out_\calF(E_3)) \cong \Sym(3)$.
    \end{enumerate}
\end{lemma}
\begin{proof}
    We note that $z_2 \not\in E_2$ satisfies
    \[[z_2, E_2] \leq [z_2, S] \leq Z(D_3) \leq Z(E_2).\]
    This implies that $[N_S(E_2), E_2] \leq Z(E_2)\Phi(E_2)$. That is, $O^{2'}(\Aut_\calF(E_2))$ centralizes $E_2/Z(E_2)\Phi(E_2)$. Thus, $O^{2'}(\Out_\calF(E_2))$ acts faithfully on $Z(E_2)\Phi(E_2)/\Phi(E_2)$ of order $2^2$. We conclude that $Z(E_2)\Phi(E_2)/\Phi(E_2)$ is a natural module for $O^{2'}(\Out_\calF(E_2)) \cong \Sym(3)$. A similar argument proves (2) using $z_1$.
\end{proof}

We recall that $\bfV_1$ is contained in $E_1$, $E_2$, $E_4$, $E_6$ and $E_8$, while $\bfV_2$ is contained in $E_1$, $E_3$, $E_5$, $E_7$ and $E_9$.

\begin{lemma} \label{lm:a14-vnorm}
    Let $\calF$ be a saturated fusion system on $S$. If $E_1 \in \calE(\calF)$, then $\bfV_1$ and $\bfV_2$ are weakly $\calF$-closed.
\end{lemma}
\begin{proof}
    We prove the assertion for $\bfV_1$; an analogous argument holds for $\bfV_2$. In Lemma \ref{lm:a14-e1}, the subgroup $\bfV_1$ was constructed to be $\Aut_\calF(E_1)$-invariant. Since $E_1 \in \calE(\calF)$, we further deduce using Lemma \ref{lm:a14-e1} that $E_6 \not\in \calE(\calF)$. Thus, it suffices to show that $\bfV_1$ is $\Aut_\calF(E_i)$-invariant for $i \in \{2, 4, 8\}$.
    
    If $i = 2$, then $J(E_2) = E_1 \cap E_2 \cong C_2^2 \times \Dih(8)^2$ has four subgroups of order $2^6$ that are elementary abelian. The action of $a \in E_2 \setminus E_1$ permutes two of these subgroups, while fixing $\bfV_1$ and another elementary abelian subgroup contained in $E_2$. Indeed, $E_2$ contains exactly two normal elementary abelian subgroups of order $2^6$. This implies that any $r \in \Aut_\calF(E_2)$ of odd order fixes $\bfV_1$. Since $E_2$ is normal in $S$, it is fully $\calF$-normalized. This implies that $\Aut_S(E_2)$ is a Sylow $2$-subgroup of $\Aut_\calF(E_2)$. As $S$ normalizes $\bfV_1$, it follows that $\Aut_\calF(E_2)$ normalizes $\bfV_1$.

    If $i \in \{4, 8\}$, then $J(E_i) \cong C_2^4 \times \Dih(8)$ has two maximal subgroups that are elementary abelian of order $2^6$. Using the same argument as above, we infer that $\Aut_\calF(E_i)$ normalizes $\bfV_1$. Therefore, $\bfV_1$ is weakly $\calF$-closed.
\end{proof}

\begin{lemma} \label{lm:a14-vi}
    Let $\calF$ be a saturated fusion system on $S$.
    \begin{enumerate}
        \item If $\{E_1, E_2\} \subseteq \calE(\calF)$, then $O_2(N_\calF(\bfV_1)) = \bfV_1$. Moreover, one of the following holds:
        \begin{enumerate}
            \item $E_4 \in \calE(\calF)$ and $\Out_\calF(\bfV_1) \cong \Sym(7)$; or
            \item $E_8 \in \calE(\calF)$ and $\Out_\calF(\bfV_1) \cong \Sym(3) \wr \Sym(3)$.
        \end{enumerate}
        
        \item If $\{E_1, E_3\} \subseteq \calE(\calF)$, then $O_2(N_\calF(\bfV_2)) = \bfV_2$. Moreover, one of the following holds:
        \begin{enumerate}
            \item $E_5 \in \calE(\calF)$ and $\Out_\calF(\bfV_2) \cong \Sym(7)$; or
            \item $E_9 \in \calE(\calF)$ and $\Out_\calF(\bfV_2) \cong \Sym(3) \wr \Sym(3)$.
        \end{enumerate}
    \end{enumerate}
\end{lemma}
\begin{proof}
    Assume first that $\{E_1, E_2 \} \subseteq \calE(\calF)$. As $E_1 \in \calE(\calF)$, we infer by Lemma \ref{lm:a14-e1} that $E_1/\bfV_1$ is an $\F_2$-permutation module for $\Out_{\calF}(E_1)\cong \Sym(3)$. Since $E_2\in\calE(\calF)$ and $E_1\cap E_2 = \bfV_1 D_1 D_2$, we deduce that
    \[\bfV_1 \leq O_2(N_\calF(\bfV_1))\leq \bigcap \limits_{\alpha\in\Aut_{\calF}(E_1)} (E_1\cap E_2)\alpha = \bfV_1.\]

    Indeed, an entirely similar argument reveals that $\bfV_1$ is the largest subgroup of $S$ invariant under both $\Aut_{\calF}(E_1)$ and $\Aut_{\calF}(E_2)$. Let $K := \Aut_\calF(\bfV_1)$. We know that $K$ satisfies the following properties:
    \begin{itemize}
        \item $K$ is isomorphic to a subgroup of $\GL_6(2)$;
        \item $O_2(K) = 1$;
        \item $O_2(\langle N_K(\Aut_{E_1}(\bfV_1)), N_K(\Aut_{E_2}(\bfV_1)) \rangle) = 1$;
        \item $\Aut_S(\bfV_1)\in \Syl_2(K)$;
        \item $\Aut_{E_1}(\bfV_1) \cong C_2^3$ and $\Aut_{E_2}(\bfV_1) \cong \Dih(8)$.
    \end{itemize}
    We make use of GAP to infer that there are precisely two choices for $K$ satisfying these properties up to $\GL_6(2)$-conjugacy. These are: $\Sym(7)$ and $\Sym(3) \wr \Sym(3)$. Parts (a) and (b) follow immediately by saturation and a consideration of the subgroup structure of $K$. An analogous result holds in case (2).
\end{proof}

\begin{proposition} \label{prp:a14-indec}
    Let $\calF$ be a saturated fusion system on $S$.
    \begin{enumerate}
        \item If $\calE(\calF) = \{E_1, E_2, E_3, E_4, E_5\}$, then $\calF$ is isomorphic to the fusion system of $\Omega^-_8(3)$.
        \item If $\calE(\calF) = \{E_1, E_2, E_3, E_4, E_9^S\}$, then $\calF$ is isomorphic to the fusion system of $\Alt(14)$.
    \end{enumerate}
\end{proposition}
\begin{proof}
    Assume first that $\calE(\calF) = \{E_1, E_2, E_3, E_4, E_5\}$, and let $\calG$ be the fusion system of $\Omega^-_8(3)$ on $S$. We note that $\calE(\calG) = \calE(\calF)$. As $\{E_1, E_2, E_4\} \subseteq \calE(\calF)$, it follows by Lemma \ref{lm:a14-vi} that $\Aut_\calF(\bfV_1) \cong \Sym(7)$. We note that there is a unique choice of $\Sym(7)$ up to $\PSL_6(2) \cong \Aut(\bfV_1)$-conjugacy. Moreover, $\bfV_1$ is fully $\calF$-normalized by Lemma \ref{lm:a14-vnorm}, with $C_S(\bfV_1) = \bfV_1$. Indeed, by Gasch{\"u}tz's theorem \cite[Theorem 3.3.2(a)]{ks06} using that $S$ splits over $\bfV_1$, we see that $\bfV_1\rtimes \Aut_{\calF}(\bfV_1)\cong N_{\Omega^-_8(3)}(\bfV_1)$. We apply the Model Theorem \cite[Theorem I.4.9]{ako} to infer that there exists some $\alpha \in \Aut(S)$ such that $N_\calF(\bfV_1) = N_\calG(\bfV_1)^\alpha$. We shall now replace $\calG$ by $\calG^\alpha$ so that $N_\calF(\bfV_1) = N_\calG(\bfV_1)$. Then we have that $\Aut_\calF(E_1) = \Aut_\calG(E_1)$, $\Aut_\calF(E_2) = \Aut_\calG(E_2)$ and $\Aut_\calF(E_4) = \Aut_\calG(E_4)$. We further know that $O^{2'}(\Out_\calF(E_3)) \cong \Sym(3)$ and $O^{2'}(\Out_\calF(E_5)) \cong \Sym(3)$. We make use of GAP again to deduce that there is at most one saturated fusion system satisfying these properties, up to $\Aut(S)$-conjugacy (see \cite{zenodo}). We conclude that $\calF$ and $\calG$ are indeed isomorphic fusion systems on $S$. 

A similar result holds when $\calE(\calF) = \{E_1, E_2, E_3, E_4, E_9^S\}$, in which case we conclude that $\calF$ is isomorphic to the fusion system of $\Alt(14)$.
\end{proof}

\begin{theorem} \label{thm:alt14}
    Let $S \cong (\Dih(8) \wr C_2) \times \Dih(8)$. If $\calF$ is a reduced fusion system on $S$, then $\calF$ is isomorphic to the fusion system of $\Alt(14)$, $\Omega^-_8(3)$, $\Alt(10) \times \Alt(6)$, or $\PSL_4(3) \times \Alt(6)$.
\end{theorem}
\begin{proof}
Assume first that $E_1 \not\in \calE(\calF)$. Then Proposition \ref{prp:a14-dec} implies that $\calF$ is isomorphic to the fusion system of $\Alt(10) \times \Alt(6)$ or $\PSL_4(3) \times \Alt(6)$. We shall now assume that $E_1 \in \calE(\calF)$. As $O^2(\calF) = \calF$ and $\Aut(S)$ is a $2$-group, we infer by Lemma \ref{lm:transfer-AOV} that
\[\bigcap_{E \in \calE(\calF)} \ker(\trf^S_E) = S'.\]
We make use of GAP to find all subsets $L \subseteq \mathfrak{P}(S)$ with $E_1 \in L$ satisfying this condition. This forces us to have:
\begin{itemize}
    \item $\{E_2, E_3\} \subseteq \calE(\calF)$; and 
    \item either $E_4 \in \calE(\calF)$ or $E_5 \in \calE(\calF)$.
\end{itemize}
We note that $E_1$ is characteristic in $S$, $E_2^{\Aut(S)} = \{E_2, E_3\}$ and $E_4^{\Aut(S)} = \{E_4, E_5\}$. As such, we may replace $\calF$ with the isomorphic fusion system $\calF^\alpha$ for some $\alpha \in \Aut(S)$ to infer that $\{E_1, E_2, E_3, E_4\} \subseteq \calE(\calF)$. We can, and do, make this choice to preserve the pair $\{\bfV_1, \bfV_2\}$. Applying Lemmas \ref{lm:a14-e1}, \ref{lm:a14-e4} and \ref{lm:a14-vi}, we have precisely two choices for $\calE(\calF)$:
\begin{enumerate}
    \item $\calE(\calF) = \{E_1, E_2, E_3, E_4, E_5\}$; or
    \item $\calE(\calF) = \{E_1, E_2, E_3, E_4, E_9^S\}$.
\end{enumerate}
The result now follows by applying Proposition \ref{prp:a14-indec}.
\end{proof}

\section*{Acknowledgments}
The second author acknowledges the support received from EPSRC (EP/W524347/1). 
He also thanks Prof. Max Horn for a discussion on running the code and later help with bug fixes.
The third author was partially supported by NSF Grant DMS-1902152 and Simons Foundation International Grant SFI-MPS-TSM-0001418 during the work on this project. 
He would like to thank Ben Blundell and Feng Chen for assistance and Kasper Andersen for helpful discussions. 
The fourth author is supported by the Heilbronn Institute for Mathematical Research.

Portions of this research were conducted with high performance computational resources provided by the Louisiana Optical Network Infrastructure (http://www.loni.org). \nocite{magma} 
The authors acknowledge UFIT Research Computing, University of Florida (https://it.ufl.edu/rc) for providing computation resources and support that have contributed to the research results reported in this publication.
The authors would like to acknowledge the assistance given by Research IT and the use of the Computational Shared Facility at The University of Manchester. 

\section*{AI Declaration}
The authors used both Claude (Fable 5.1 and Opus 5.5) and ChatGPT Astra 6.2 in checking this document for correctness. The open source fusion systems GAP package \cite{PACKAGE} has been improved by the community with the aid of AI tools.

\bibliography{nat}
\bibliographystyle{alpha}

\end{document}